\documentclass[11pt,a4paper,reqno]{amsart}

\usepackage[T1]{fontenc}
\usepackage[english]{babel}
\usepackage{mathtools,amssymb}
\usepackage{libertinus}
\usepackage[cal=boondoxo,bb=ams]{mathalfa}
\usepackage{microtype}

\usepackage[
  a4paper,
  left=30mm, right=30mm,
  top=27mm, bottom=30mm,
  headsep=8mm, footskip=13mm,
  heightrounded
]{geometry}
\usepackage{enumitem,etoolbox,needspace}
\usepackage{xcolor,tikz,float}
\usetikzlibrary{decorations.pathreplacing,patterns}

\allowdisplaybreaks[2]
\setlist[itemize]{leftmargin=2.1em,itemsep=0.25em,topsep=0.45em,parsep=0pt}
\setlist[enumerate]{leftmargin=2.1em,itemsep=0.25em,topsep=0.45em,parsep=0pt}

\makeatletter
\def\@settitle{%
  \begin{center}
    \vspace*{-0.4em}
    {\normalfont\bfseries\fontsize{17}{21}\selectfont\@title\par}
    \vspace{0.7em}
  \end{center}%
}
\patchcmd{\@setauthors}{\centering\footnotesize}{\centering\normalsize}{}{}
\patchcmd{\@setauthors}{\MakeUppercase{\authors}}{\authors}{}{}
\patchcmd{\maketitle}{\uppercasenonmath\shorttitle}{}{}{}
\patchcmd{\maketitle}{\@nx\MakeUppercase{\the\toks@}}{\the\toks@}{}{}
\renewcommand\section{\@startsection{section}{1}{\z@}%
  {1.5\baselineskip plus 0.2\baselineskip minus 0.1\baselineskip}%
  {0.65\baselineskip}{\normalfont\Large\bfseries}}
\renewcommand\subsection{\@startsection{subsection}{2}{\z@}%
  {1.15\baselineskip plus 0.2\baselineskip minus 0.1\baselineskip}%
  {0.45\baselineskip}{\normalfont\large\bfseries}}
\makeatother

\usepackage[hidelinks,pdfencoding=auto]{hyperref}

\numberwithin{equation}{section}
\theoremstyle{plain}
\newtheorem{theorem}{Theorem}[section]
\newtheorem{lemma}{Lemma}[section]
\newtheorem{prop}{Proposition}[section]
\theoremstyle{remark}
\newtheorem{remark}{Remark}[section]

\newcommand{\ml}{\mathcal}
\newcommand{\mb}{\mathbb}
\newcommand{\dd}{\,\mathrm{d}}
\newcommand{\lin}{\mathrm{lin}}
\newcommand{\pStr}{p_{\mathrm{Str}}}
\newcommand{\Duh}{\ml D}
\newcommand{\br}[1]{\langle #1\rangle}
\DeclareMathOperator{\supp}{supp}
\DeclareMathOperator*{\esssup}{ess\,sup}

\title[The Strauss exponent for radial strongly damped waves]
  {The Strauss exponent for strongly damped waves: the~radial~case}
\author[W. Chen]{Wenhui Chen}
\address{School of Mathematics and Information Science, Guangzhou University,
  Guangzhou 510006, P. R. China}
\email{wenhui.chen.math@gmail.com}
\date{}

\hypersetup{
  pdftitle={The Strauss exponent for strongly damped waves: the radial case},
  pdfauthor={Wenhui Chen},
  pdfkeywords={semilinear wave equation, strong damping, Strauss exponent, radial solutions,
    global in-time existence, finite-time blow-up}
}

\begin{document}

\begin{abstract}
  For the semilinear strongly damped wave equation in high dimensions, that is
  \begin{align*}
    u_{tt}-\Delta u-\Delta u_t=|u|^p\ \ \mbox{in}\ \ \mathbb{R}^n\ (n\geqslant4),
  \end{align*}
  we identify the Strauss exponent $p_{\mathrm{Str}}(n)$ of the classical semilinear wave equation as our
  critical exponent, at least in the radial framework.
  For $p>p_{\mathrm{Str}}(n)$, we use a weighted average of the free wave propagator to obtain global
  in-time Sobolev solutions with pointwise decay for sufficiently small data.
  For $1<p<p_{\mathrm{Str}}(n)$, we prove finite-time blow-up whenever the initial velocity $u_1$
  satisfies $\int_{\mathbb R^n}u_1(x)\,\mathrm{d} x>0$.
  To justify it, we derive a recursive lower bound for the integral of the nonlinearity $|u|^p$ over
  expanding space-time cylinders $[0,R]\times B_R$ by testing with a new positive adjoint weight and
  estimating the weighted contribution of the solution outside the wave front $|x|>R^{\frac{1}{p}}+t$.
  This answers the critical exponent question from D'Abbicco and Reissig (2014) for radial data in
  dimensions $n\geqslant4$.
\end{abstract}

\maketitle
\enlargethispage{2pt}

\section{Introduction}\label{Sec-Intro}

We in the present manuscript study the Cauchy problem for the semilinear wave equation with strong
damping, namely,
\begin{align}\label{Main-Problem}
  \begin{cases}
    u_{tt}-\Delta u-\Delta u_t=|u|^p, & x\in\mb R^n,\ t>0,\\
    (u,u_t)(0,x)=(u_0,u_1)(x), & x\in\mb R^n,
  \end{cases}
\end{align}
with the power $p>1$.
Our aim is to determine the critical exponent $p_{\mathrm{crit}}=p_{\mathrm{crit}}(n)$ (i.e. the
threshold condition on $p$ for global in-time existence and finite-time blow-up of solutions) for
compactly supported radial data in dimensions $n\geqslant4$.

Early work before 2026 on \eqref{Main-Problem} reached both global in-time existence and nonexistence
results, whereas the critical exponent remained open for all $n\geqslant2$.
For $1<p\leqslant\frac{n+1}{n-1}$ with $n\geqslant2$, the Liouville theorem in
\cite[Theorem~4.2]{DAmbrosio-Lucente} excludes global in-time weak solutions.
In the same range of $p$, \cite[Theorem~9 and Remark~10]{DAbbicco-Reissig} rules out sufficiently regular
global in-time nonnegative solutions for smooth compactly supported data with
$\int_{\mb R^n}u_1(x)\dd x>0$.
For $n\geqslant2$ and $p>\frac{n+2}{n-1}$ with $p\geqslant2$ as well as $p(n-4)\leqslant n$, sufficiently
small data in $(H^2\cap L^1)\times(L^2\cap L^1)$ generate global in-time solutions in
\cite[Theorem~2]{DAbbicco-Reissig}.
Concerning the linearized Cauchy problem, previous studies obtained decay estimates in \cite{Shibata},
asymptotic profiles (associated with optimal growth estimates) in
\cite{Ikehata-Todorova-Yordanov,Ikehata=2014,Ikehata-Onodera,Barrera-Volkmer,Michihisa}, and derived
sharp low-frequency $L^p$--$L^q$ estimates in \cite{DAbbicco-Ebert=2025}.
For another, related work on semilinear problems addressed global in-time existence or blow-up for
structurally damped $\sigma$-evolution equations in
\cite{DAbbicco-Ebert=2017,Dao-Reissig,DAbbicco-Ebert=2022}, as well as semilinear wave equations with
combined strong and frictional damping $-\Delta u_t+u_t$ in \cite{Ikehata-Takeda=2017,DAbbicco=2017},
time-dependent strong damping $-b(t)\Delta u_t$ in \cite{Fino-Hamza}, or its fractional analogue in
\cite{Kirane-Fino-Kerbal-Laadhari=2024}.

Determining the critical exponent for \eqref{Main-Problem} required a closer analysis of how the strong
damping term $-\Delta u_t$ affects the nonlinear evolution in the range of $p$ left open according to the
results above.
For low dimensions $n\in\{2,3\}$, sharp estimates for the oscillatory Fourier multipliers yielded global
in-time existence, while positivity of the fundamental solution associated with $u_1$ played a central
role in the blow-up proofs.
For $n=3$, \cite[Corollary~2.6]{Chen} gives $p_{\mathrm{crit}}(3)=\frac{7}{3}$, carrying global in-time
existence for sufficiently small data in $(H^2\cap L^1)\times(L^2\cap L^1)$ when $p>p_{\mathrm{crit}}(3)$
and finite-time blow-up for suitable arbitrarily small data when $1<p\leqslant p_{\mathrm{crit}}(3)$.
For $n\geqslant2$ and $u_0=0$, global in-time existence was subsequently proved in
\cite[Theorem~4 and (15)]{DAbbicco} for sufficiently small $u_1\in L^{s_0}\cap L^1$ with
$s_0>\frac{n}{2}$ whenever
\begin{align*}
  p>p_{\mathrm{low}}(n):=\frac{n+1}{n-1}+\frac{1}{3}.
\end{align*}
Note that $p_{\mathrm{low}}(3)\equiv p_{\mathrm{crit}}(3)$, as follows from \cite{Chen}
and \cite{DAbbicco}.
For $n=2$, finite-time blow-up was demonstrated for $1<p\leqslant3$ in \cite[Theorem~2.2]{Fino-Hamza} and
very recently for $2<p\leqslant p_{\mathrm{low}}(2)=3+\frac{1}{3}$ in \cite[Theorem~2.1]{Chen-2D}, which,
together with the global in-time existence result in \cite{DAbbicco}, concludes
$p_{\mathrm{low}}(2)\equiv p_{\mathrm{crit}}(2)$, at least for data $(0,u_1)$.
For $n\geqslant4$, nevertheless, determining $p_{\mathrm{crit}}(n)$ remained an open problem (see
Table~\ref{Tab-Prior-Bounds}).

\begin{table}[H]
  \vspace{\baselineskip}
  \centering
  \begingroup
  \definecolor{sdwGap}{HTML}{A32E39}
  \small

  \begin{tikzpicture}[
    x=\linewidth, y=1mm, inner sep=0pt, outer sep=0pt,
    axis/.style={line width=.50pt},
    gap/.style={draw=sdwGap, line width=.9pt, dash pattern=on 3pt off 1.7pt},
    brace/.style={decorate, decoration={brace, mirror, amplitude=4.2pt},
                  line width=.42pt},
    included/.style={circle, draw, fill=black, line width=.45pt,
                     minimum size=2.9pt},
    excluded/.style={included, fill=white},
    unbounded/.style={coordinate},
    reference/.style={font=\footnotesize, anchor=north, fill=white, inner xsep=.6pt},
    guide/.style={black!35, densely dotted, line width=.3pt},
    axis label/.style={font=\small, anchor=south, yshift=1.2mm},
    regime/.style={font=\footnotesize\itshape},
  ]

    \newcommand{\sdwRangeRef}[6]{%
      \draw[brace] (#1,{#3-.65}) -- (#2,{#3-.65});
      \node[#4] at (#1,#3) {};
      \node[#5] at (#2,#3) {};
      \node[reference] at ({(#1+#2)/2},{#3-2.8}) {#6};
    }
    \newcommand{\sdwLandmark}[2]{%
      \draw[line width=.35pt] (#1,-.55) -- (#1,.55);
      \node[axis label] at (#1,0) {$#2$};
    }
    \newcommand{\sdwAxisEnds}[2]{%
      \node[anchor=west] at (.008,0) {$#1$};
      \sdwLandmark{.162}{1}
      \node[axis label, anchor=south east] at (.989,0) {$#2$};
    }
    \newcommand{\sdwEarlyBlowup}{\cite{DAmbrosio-Lucente}~(2003), \cite{DAbbicco-Ebert=2017}~(2017)}
    \newcommand{\sdwRowRule}[1]{\draw[black!30, line width=.25pt] (0,#1) -- (1,#1);}

    \newcommand{\sdwBlowupBand}[2]{%
      \fill[orange!7] (#1,0) rectangle (#2,3.9);
      \fill[pattern=north east lines,pattern color=orange!45!white] (#1,0) rectangle (#2,3.9);
    }
    \newcommand{\sdwExistenceBand}[2]{%
      \fill[cyan!7] (#1,0) rectangle (#2,3.9);
      \fill[pattern=dots,pattern color=blue!35!white] (#1,0) rectangle (#2,3.9);
    }

    \draw[line width=.7pt] (0,0) -- (1,0);
    \node[anchor=west] at (.008,-3.7) {Dimension};
    \node[anchor=west] at (.162,-3.7) {Exponent $p$};
    \node[anchor=east, font=\footnotesize] at (.99,-3.7)
      {Brace endpoints\hspace{1.8mm}$\circ$ open\hspace{2mm}$\bullet$ closed};
    \draw[line width=.4pt] (0,-7.4) -- (1,-7.4);

    \begin{scope}[yshift=-18mm]
      \sdwBlowupBand{.162}{.980}
      \draw[axis, ->] (.162,0) -- (.982,0);
      \sdwAxisEnds{n=1}{p_{\mathrm{crit}}=+\infty}
      \node[regime] at (.571,5.8) {Blow-up};
      \sdwRangeRef{.162}{.974}{0}{excluded}{unbounded}{\sdwEarlyBlowup}
    \end{scope}
    \sdwRowRule{-27}

    \begin{scope}[yshift=-39mm]
      \sdwBlowupBand{.162}{.596}
      \sdwExistenceBand{.596}{.980}
      \draw[axis, ->] (.162,0) -- (.982,0);
      \draw[guide] (.348,-.6) -- (.348,-8.4);
      \draw[guide] (.596,-.6) -- (.596,-11.0);
      \sdwAxisEnds{n=2}{+\infty}
      \sdwLandmark{.348}{2}
      \sdwLandmark{.534}{3}
      \sdwLandmark{.596}{\frac{10}{3}\mathrlap{\,=p_{\mathrm{crit}}}}
      \sdwLandmark{.720}{4}
      \node[included] at (.596,0) {};
      \node[regime] at (.379,7.3) {Blow-up};
      \node[regime] at (.785,7.3) {Global in-time existence};
      \sdwRangeRef{.162}{.534}{0}{excluded}{included}{\sdwEarlyBlowup}
      \sdwRangeRef{.720}{.974}{-1.6}{excluded}{unbounded}{\cite{DAbbicco-Reissig}~(2014)}
      \sdwRangeRef{.348}{.596}{-8.4}{excluded}{included}{\cite{Chen-2D}~(2026)}
      \sdwRangeRef{.596}{.974}{-11.0}{excluded}{unbounded}{\cite{DAbbicco}~(2026)}
    \end{scope}
    \sdwRowRule{-57.5}

    \begin{scope}[yshift=-69.5mm]
      \sdwBlowupBand{.162}{.695333}
      \sdwExistenceBand{.695333}{.980}
      \draw[axis, ->] (.162,0) -- (.982,0);
      \draw[guide] (.562,-.6) -- (.562,-8.4);
      \draw[guide] (.695333,-.6) -- (.695333,-11.0);
      \sdwAxisEnds{n=3}{+\infty}
      \sdwLandmark{.562}{2}
      \sdwLandmark{.695333}{\mathllap{p_{\mathrm{crit}}=\,}\frac{7}{3}}
      \sdwLandmark{.762}{\frac{5}{2}}
      \node[included] at (.695333,0) {};
      \node[regime] at (.429,7.3) {Blow-up};
      \node[regime] at (.835,7.3) {Global in-time existence};
      \sdwRangeRef{.162}{.562}{0}{excluded}{included}{\sdwEarlyBlowup}
      \sdwRangeRef{.762}{.974}{-1.6}{excluded}{unbounded}{\cite{DAbbicco-Reissig}~(2014)}
      \begin{scope}[reference/.append style={xshift=-6.5mm}]
        \sdwRangeRef{.562}{.695333}{-8.4}{excluded}{included}{\cite[Theorem~2.3]{Chen}~(2026)}
      \end{scope}
      \sdwRangeRef{.695333}{.974}{-11.0}{excluded}{unbounded}
        {\cite{Chen}~(2026), \cite{DAbbicco}~(2026)}
    \end{scope}
    \sdwRowRule{-88}

    \begin{scope}[yshift=-100mm]
      \sdwBlowupBand{.162}{.464}
      \sdwExistenceBand{.615}{.980}
      \draw[axis] (.162,0) -- (.464,0);
      \draw[gap] (.464,0) -- (.615,0);
      \draw[axis, ->] (.615,0) -- (.982,0);
      \sdwAxisEnds{n=4}{+\infty}
      \sdwLandmark{.464}{\frac{5}{3}}
      \sdwLandmark{.615}{2}
      \node[regime] at (.313,7.3) {Blow-up};
      \node[regime, text=sdwGap] at (.5395,7.3) {Gap};
      \node[regime] at (.795,7.3) {Global in-time existence};
      \sdwRangeRef{.162}{.464}{0}{excluded}{included}{\sdwEarlyBlowup}
      \sdwRangeRef{.615}{.974}{0}{excluded}{unbounded}
        {\cite{DAbbicco-Reissig}~(2014), \cite{DAbbicco}~(2026)}
    \end{scope}
    \sdwRowRule{-109}

    \begin{scope}[yshift=-121mm]
      \sdwBlowupBand{.162}{.389}
      \sdwExistenceBand{.615}{.980}
      \draw[axis] (.162,0) -- (.389,0);
      \draw[gap] (.389,0) -- (.615,0);
      \draw[axis, ->] (.615,0) -- (.982,0);
      \sdwAxisEnds{n\geqslant5}{+\infty}
      \sdwLandmark{.389}{\frac{n+1}{n-1}}
      \sdwLandmark{.615}{p_{\mathrm{low}}(n)=\frac{n+1}{n-1}+\frac{1}{3}}
      \node[regime] at (.276,7.3) {Blow-up};
      \node[regime, text=sdwGap] at (.502,7.3) {Gap};
      \node[regime] at (.795,7.3) {Global in-time existence};
      \sdwRangeRef{.162}{.389}{0}{excluded}{included}{\sdwEarlyBlowup}
      \sdwRangeRef{.615}{.974}{0}{excluded}{unbounded}{\cite{DAbbicco}~(2026)}

      \node[axis label, font=\footnotesize] at (.730,-13.8) {$2$};
      \node[axis label, font=\footnotesize] at (.934,-13.8) {$\frac{n}{n-4}$};
      \sdwRangeRef{.730}{.934}{-13.8}{included}{included}
        {\cite{DAbbicco-Reissig}~(2014), $5\leqslant n\leqslant7$}
      \node[included] at (.730,-21.6) {};
      \node[anchor=east, font=\footnotesize] at (.716,-21.6)
        {\cite{DAbbicco-Reissig}~(2014), $n=8$, $p=2$};
    \end{scope}
    \draw[line width=.7pt] (0,-145.7) -- (1,-145.7);
  \end{tikzpicture}
  \endgroup
  \caption{Previously known ranges of $p$ for blow-up and global in-time existence}
  \label{Tab-Prior-Bounds}
\end{table}

In this paper, we show that for $n\geqslant4$ the critical exponent of \eqref{Main-Problem} in the radial
framework surprisingly coincides with the Strauss exponent $\pStr(n)$, which is the well-known critical
exponent for the classical semilinear wave equation
\begin{align*}
  u^{\mathrm W}_{tt}-\Delta u^{\mathrm W}=|u^{\mathrm W}|^p\ \ \mbox{in}\ \ \mb R^n.
\end{align*}
See \cite{John,Strauss,Sideris,GLS,Yordanov-Zhang,Zhou} and the references given therein.
More precisely, $\pStr(n)$ denotes the positive root of the polynomial
\begin{align}\label{Strauss-Polynomial}
  \gamma(p,n):=2+(n+1)p-(n-1)p^2 .
\end{align}
For $n\geqslant4$, our results cover every $p\ne\pStr(n)$ in the gaps indicated in
Table~\ref{Tab-Prior-Bounds}.
Combining the 1D blow-up result in \cite{DAbbicco-Ebert=2017}, the results in
\cite{Chen,DAbbicco,Chen-2D} for $n\in\{2,3\}$, and Theorems~\ref{Thm-Global} and~\ref{Thm-Blowup}, we
claim that $p_{\mathrm{crit}}(n)=\min\big\{p_{\mathrm{low}}(n),\,p_{\mathrm{Str}}(n)\big\}$ if
$n\geqslant 2$, to be specific,
\begin{align*}
  p_{\mathrm{crit}}(n)=
  \begin{cases}
    +\infty & \mbox{if}\ \ n=1,\\
    p_{\mathrm{low}}(n) & \mbox{if}\ \ n\in\{2,3\},\\
    \pStr(n) & \mbox{if}\ \ n\geqslant4.
  \end{cases}
\end{align*}
Here, $p_{\mathrm{low}}(4)\equiv\pStr(4)$, whereas $\pStr(n)<p_{\mathrm{low}}(n)$ for $n\geqslant5$.
It means that the strong damping term $-\Delta u_t$ lowers the critical exponent relative to the
classical wave equation for $n\in\{2,3\}$, but for $n\geqslant4$ the radial problem has the same critical
exponent as it.
In Section~\ref{Sec-Final}, we finally conjecture small data global in-time existence at $p=\pStr(n)$
for $n\geqslant4$.

In the global in-time existence arguments of \cite{DAbbicco-Reissig} and \cite{DAbbicco}, the estimates
for the Duhamel term involve
\begin{align*}
  \big\||u(s,\cdot)|^p\big\|_{L^1}\allowbreak=\int_{\mb R^n}|u(s,y)|^p\dd y\ \ \mbox{at each time}\ \ s,
\end{align*}
so the position $y\in\mb{R}^n$ of the source relative to the wave cone no longer enters the subsequent
time integral.
Retaining this information for \eqref{Main-Problem} is delicate because the strong damping term
$-\Delta u_t$ destroys finite propagation from the wave equation explained in \cite{Chen-Nakao,Chen}.
Reconsidering the nonnegative three-dimensional velocity kernel from \cite{Chen}, we represent the
strongly damped velocity propagator when $n\geqslant 4$ as a weighted average of free wave propagators as
well as show that this averaging preserves the decay away from the wave cone needed in the
nonlinear estimate.
For radial data, the kernel estimates of \cite{DMO} then allow us to retain the characteristic geometry
of the free wave when dealing with the Duhamel term in the next weighted $L^\infty$ norm:
\begin{align*}
  \|\omega_\kappa u\|_{L^\infty((0,\infty)\times\mb R^n)}
  :=\esssup_{t>0,\,r>0}
  \left(\br{r}^{\frac{n-1}{2}}\br{t-r}^{\kappa}|u(t,r)|\right)
\end{align*}
with a suitable parameter $\kappa>0$, carrying $r=|x|$.
For every $p>\pStr(n)$, the integrability condition along the characteristics is compatible with the
decay required by this norm, yielding the global in-time existence and pointwise decay stated in
Theorem~\ref{Thm-Global} for sufficiently small, compactly supported radial data.

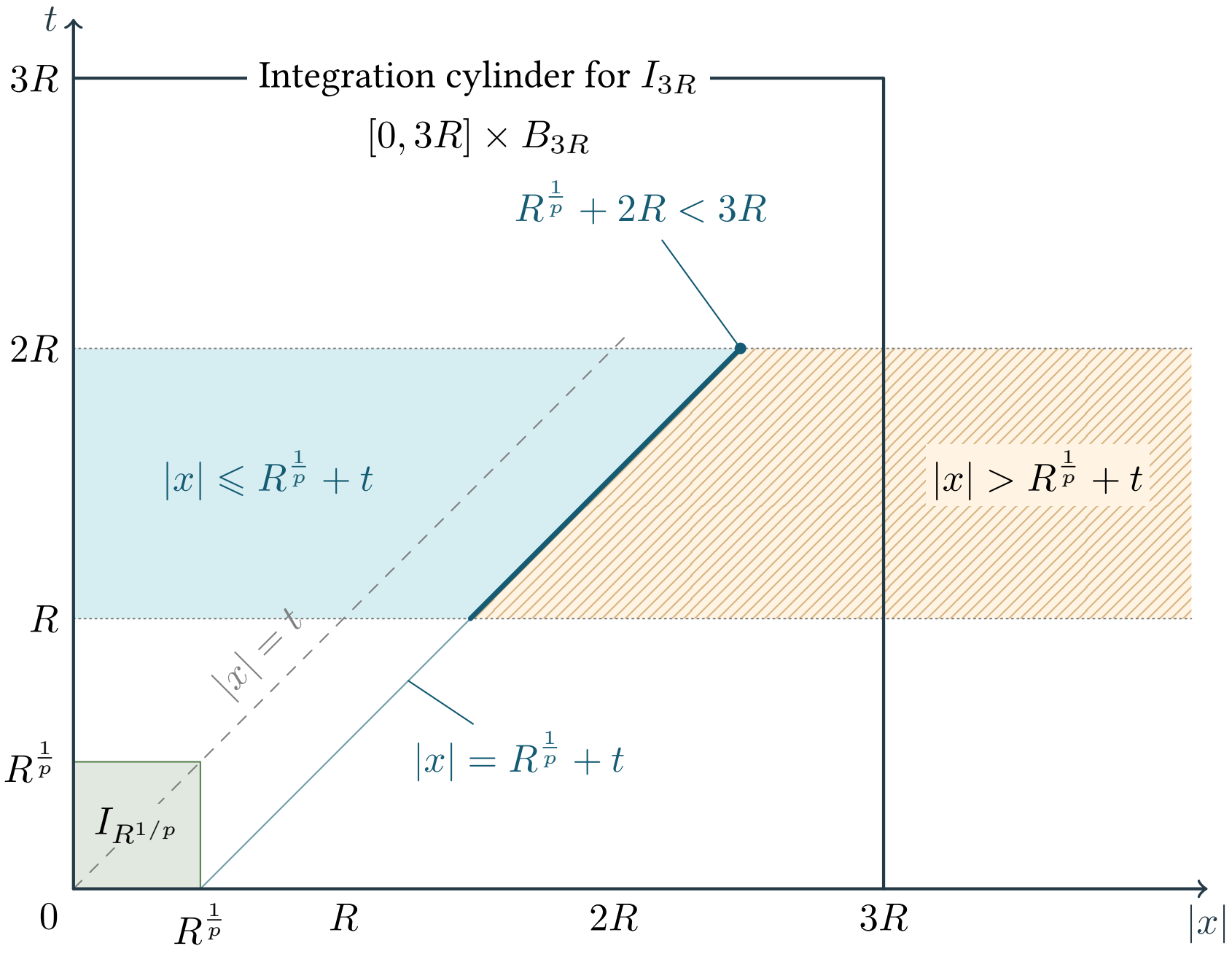
\begin{figure}[H]
  \centering
  \begin{tikzpicture}[
    x=2.45cm, y=2.45cm,
    font=\small,
    line cap=round, line join=round
  ]
    \definecolor{sdwFrame}{HTML}{253A47}
    \definecolor{sdwBlue}{HTML}{145B73}
    \definecolor{sdwBlueFill}{HTML}{D6EDF2}
    \definecolor{sdwOrange}{HTML}{D8B786}
    \definecolor{sdwOrangeFill}{HTML}{FFF4E3}
    \definecolor{sdwGreen}{HTML}{598252}

    \def\shiftR{0.47}
    \coordinate (A) at ({1+\shiftR},1);
    \coordinate (B) at ({2+\shiftR},2);

    \fill[sdwBlueFill]
      (0,1) -- (A) -- (B) -- (0,2) -- cycle;
    \path[fill=sdwOrangeFill, postaction={
      pattern=north east lines, pattern color=sdwOrange}]
      (A) -- (4.14,1) -- (4.14,2) -- (B) -- cycle;
    \foreach \y in {1,2}
      \draw[densely dotted, gray] (0,\y) -- (4.14,\y);

    \filldraw[fill=sdwGreen!18, draw=sdwGreen]
      (0,0) rectangle (\shiftR,\shiftR);
    \draw[dashed, gray] (0,0) -- (2.06,2.06);
    \draw[sdwBlue!60] (\shiftR,0) -- (A);
    \draw[sdwBlue, line width=1.3pt] (A) -- (B);
    \fill[sdwBlue] (B) circle (1.5pt);

    \draw[sdwFrame, thick] (0,3) -- (3,3) -- (3,0);
    \node[fill=white, inner xsep=3pt] at (1.5,3)
      {Integration cylinder for $I_{3R}$};
    \node at (1.5,2.78) {$[0,3R]\times B_{3R}$};

    \draw[sdwBlue, thin] (B) -- (2.18,2.40);
    \node[text=sdwBlue] at (2.10,2.54)
      {$R^{\frac{1}{p}}+2R<3R$};

    \node[text=sdwBlue] at (.72,1.53)
      {$|x|\leqslant R^{\frac{1}{p}}+t$};
    \node[fill=sdwOrangeFill, inner sep=1.5pt] at (3.57,1.53)
      {$|x|>R^{\frac{1}{p}}+t$};
    \node[fill=sdwGreen!18, inner sep=1pt] at (.235,.235)
      {$I_{R^{1/p}}$};
    \node[rotate=45, text=gray, above] at (.78,.78)
      {$|x|=t$};
    \draw[sdwBlue, thin] ({.77+\shiftR},.77) -- (1.48,.61);
    \node[text=sdwBlue] at (1.65,.49)
      {$|x|=R^{\frac{1}{p}}+t$};

    \draw[->, sdwFrame, thick] (0,0) -- (4.20,0)
      node[below] {$|x|$};
    \draw[->, sdwFrame, thick] (0,0) -- (0,3.22)
      node[left] {$t$};
    \node[below left] at (0,0) {$0$};
    \foreach \z/\lab in {\shiftR/{R^{\frac{1}{p}}},1/R,2/{2R},3/{3R}} {
      \node[below] at (\z,0) {$\lab$};
      \node[left] at (0,\z) {$\lab$};
    }
  \end{tikzpicture}
  \caption{Integration regions in the $(|x|,t)$-plane}
  \label{Fig-Blowup-Regions}
\end{figure}

In the blow-up argument, we are going to consider the nonlinear source integral
\begin{align*}
  I_R:=\int_0^R\int_{|y|<R}|u(s,y)|^p\dd y\dd s.
\end{align*}
The authors of \cite{Fino-Hamza} (see also \cite{DAbbicco-Ebert=2017,DAbbicco-Reissig}, analogously)
arrived at $I_R\lesssim R^{n+1-2p'}$ via the space-time cutoff argument.
As a consequence, in the remaining open range $\frac{n+1}{n-1}<p<\pStr(n)$ leading to $n+1-2p'>0$, the
functional $I_R$ may grow polynomially.
To overcome this difficulty by obtaining a lower bound for $I_{3R}$, we are going to adapt the adjoint
test function method from semilinear wave equations proposed in \cite{Yordanov-Zhang}.
For initial data supported in $B_{R_{\mathrm{in}}}$ with $R_{\mathrm{in}}>0$, finite propagation of wave
equations implies
\begin{align}\label{Crucial-01}
  \int_{|x|>R_{\mathrm{in}}+t}|u^{\mathrm W}(t,x)|\Psi^{\mathrm W}(t,x)\dd x=0
  \ \ \mbox{for}\ \ u^{\mathrm W}_{tt}-\Delta u^{\mathrm W}
  =|u^{\mathrm W}|^p ,
\end{align}
in which $\Psi^{\mathrm W}$ denotes the positive adjoint weight used in \cite{Yordanov-Zhang}.
Unfortunately, this identity \eqref{Crucial-01} is no longer available for our problem
\eqref{Main-Problem}, due to the strong damping term $-\Delta u_t$ destroying finite propagation.
In the present manuscript, via a new positive solution $\Psi_b$ to the linearized adjoint equation with
$b=R^{-\frac{1}{p}}$, we are able to introduce a spatial cutoff when testing \eqref{Main-Problem}
with $\Psi_b$.
In our radial framework, the weighted exterior estimate in Lemma~\ref{Lem-Exterior} removes this cutoff
and replaces the crucial property \eqref{Crucial-01} by the following one (with an $o(1)$-remainder):
\begin{align*}
  \int_R^{2R}\int_{|x|>R^{\frac{1}{p}}+t}|u(t,x)|\Psi_b(t,x)\dd x\dd t
  \lesssim R^{-1}\ \ \mbox{as}\ \ R\gg1 .
\end{align*}
For $R\leqslant t\leqslant2R$, the interior region $|x|\leqslant R^{\frac{1}{p}}+t$ belongs to the
cylinder in $I_{3R}$ (see Figure~\ref{Fig-Blowup-Regions}).
\noindent Combining the exterior estimate with a suitable restriction argument, we will deduce
\begin{align*}
  I_{3R}\gtrsim R^{\frac{\gamma(p,n)}{2p}}I_{R^{1/p}}^p
  \ \ \mbox{for}\ \ R\gg1 .
\end{align*}
Thanks to $\gamma(p,n)>0$ in the subcritical Strauss case $p<p_{\mathrm{Str}}(n)$, finite iterations of
the last inequality contradict the derived upper bound for $I_R$ as $R\to\infty$.
It indicates the finite-time blow-up stated in Theorem~\ref{Thm-Blowup}.

At the critical exponent $p_{\mathrm{crit}}(n)=p_{\mathrm{low}}(n)$ for $n\in\{2,3\}$, finite-time
blow-up for suitable arbitrarily small data was proved in \cite[Theorem~2.1]{Chen-2D} and
\cite[Theorem~2.3]{Chen}, respectively (see Table~\ref{Tab-Prior-Bounds}).
When $n=4$, however, the choice $(u_0,u_1)=(0,\varepsilon g)$ with any fixed radial function
$g\in\ml C_0^\infty(\mb R^4)$ fulfilling $\int_{\mathbb{R}^4}g(x)\dd x>0$ yields global in-time existence
at $p=\pStr(4)$ for all sufficiently small $\varepsilon>0$ (see Theorem~\ref{Thm-Critical-Example}(ii)
in detail).
This result motivates our amazing conjecture on small data global in-time existence in the critical case
$p=\pStr(n)$ for $n\geqslant4$.

\par\addvspace{\baselineskip}
\paragraph{Notation.}
Let us define throughout this paper $r:=|x|$, $N:=\frac{n-1}{2}$, $\br{s}:=1+|s|$ and
\begin{align*}
B_R:=\{x\in\mb R^n:|x|<R\}\ \ \mbox{with}\ \ R>0.
\end{align*}
For a radial function, we use the same notation for the function and its radial profile, writing, for
instance, $u(t,r)$ with $r=|x|$.
Spatial function spaces are on $\mb R^n$ unless a domain is indicated.
Moreover, we write $L^q_{t,x}:=L^q((0,\infty)\times\mb R^n)$ for $q\in\{2,\infty\}$.
For $p>1$, we denote its H\"older conjugate exponent by $p':=\frac{p}{p-1}$.
We write $f\lesssim g$ if $f\leqslant Cg$ with a uniform constant $C>0$, and $f\asymp g$ if
$f\lesssim g\lesssim f$.
A subscript on $\lesssim$ indicates dependence of the implicit constant on the indicated parameters.
We use the spatial Fourier transform
\begin{align*}
  \widehat f(\xi)=\ml F f(\xi):=\int_{\mb R^n}\mathrm e^{-ix\cdot\xi}f(x)\dd x
\end{align*}
and, for a symbol $\chi$, define the Fourier multiplier $\chi(D)$ by
$\chi(D)f:=\ml F^{-1}(\chi\widehat f)$.
In particular, we write $|D|^s$ with $s\in\mb R$ for the Fourier multiplier with symbol $|\xi|^s$.
For a function $f$ and a finite measure $\nu$ on $[0,\infty)$, we write their Laplace transforms in
time as
\begin{align*}
  \widetilde f(z):=\int_0^\infty\mathrm{e}^{-zt} f(t)\dd t
  \ \ \text{and}\ \ \widetilde\nu(z):=\int_{[0,\infty)}\mathrm{e}^{-zt}\dd\nu(t),
\end{align*}
whenever these integrals converge.

\section{Main results}\label{Sec-Results}

Let $K_0(t)$ and $K_1(t)$ denote the linear propagators for the initial displacement $u_0$ and velocity
$u_1$, respectively (see \cite[(2.3)--(2.5)]{Shibata} for their Fourier multipliers).
For $0<T\leqslant\infty$, we call $u=u(t,x)$ a mild solution to \eqref{Main-Problem} on $[0,T)$ if
\begin{align}\label{Solution-Class}
  u\in\ml C([0,T),H^2)\cap\ml C^1([0,T),L^2)\cap L^p_{\mathrm{loc}}([0,T),L^{2p}),
\end{align}
and, for every $t\in[0,T)$, it holds that
\begin{align}\label{Mild-Equation}
  u(t,\cdot)=K_0(t)u_0(\cdot)+K_1(t)u_1(\cdot)
  +\int_0^t K_1(t-s)|u(s,\cdot)|^p\dd s\ \ \text{in}\ \ H^2.
\end{align}
Throughout this section, solutions are understood in the sense of
\eqref{Solution-Class}--\eqref{Mild-Equation}.

\begin{theorem}[Small data global in-time existence]\label{Thm-Global}
  Let $p$ be in the range
  \begin{align*}
    p>\pStr(n)\ \ \mbox{for}\ \ n\geqslant4.
  \end{align*}
  Suppose that the initial data $(u_0,u_1)\in W^{2,\infty}\times W^{2,\infty}$ are radial and supported
  in $B_{R_{\mathrm{in}}}$ for some $R_{\mathrm{in}}>0$.
  Fix $q\in(\pStr(n),p]$ with $q<1+\frac{2}{N}$ and $\kappa\in[\frac{2}{q-1}-N,\frac{1}{q})$.
  There exist constants $c_*,C>0$, depending only on $n,p,q,\kappa$ and $R_{\mathrm{in}}$, such that if
  \begin{align}\label{Data-Small}
    \|(u_0,u_1)\|_{W^{2,\infty}\times W^{2,\infty}}\leqslant c_*,
  \end{align}
  then the Cauchy problem \eqref{Main-Problem} admits a radial global in-time mild solution satisfying
  \begin{align}\label{Global-Decay}
    |u(t,x)|\leqslant C\br{r}^{-N}\br{t-r}^{-\kappa}
    \|(u_0,u_1)\|_{W^{2,\infty}\times W^{2,\infty}}
  \end{align}
  for almost every $(t,x)\in(0,\infty)\times\mb R^n$.
  On each finite interval $[0,T]$, it is unique among mild solutions in $L^\infty((0,T)\times\mb R^n)$.
\end{theorem}

\begin{remark}\label{Rem-Regularity}
  \enlargethispage{\baselineskip}
  For every $T>0$, \eqref{Global-Decay} bounds $u$ in $L^\infty((0,T)\times\mb R^n)$, and
  \eqref{Solution-Class} gives $u_t\in\ml C([0,T],L^2)$.
  Since $|\partial_t(|u|^p)|\leqslant p|u|^{p-1}|u_t|$, we have
  $\partial_t(|u|^p)\in L^\infty((0,T),L^2)$.
  For the time-differentiated equation, the initial data are $u_1\in H^2$ and
  $\Delta(u_0+u_1)+|u_0|^p\in L^2$, respectively, thanks to our assumption $u_0,u_1\in W^{2,\infty}$
  being compactly supported.
  In the differentiated Duhamel integral formula, the initial endpoint (of the integral) contributes
  $K_1(t)|u_0|^p$ and the source becomes $\partial_t(|u|^p)$.
  Applying \eqref{Local-Linear} to this source gives the following improved regularity of the global
  in-time solution under the same hypotheses as Theorem~\ref{Thm-Global}:
  \begin{align*}
    u\in\ml C^1([0,T],H^2)\cap\ml C^2([0,T],L^2)\ \ \text{for every}\ \ T>0 .
  \end{align*}
  In particular, $u$ satisfies \eqref{Main-Problem} in $L^2$ for every $t\geqslant0$.
\end{remark}

\Needspace{5\baselineskip}
\begin{remark}\label{Rem-Parameters}
  Since $N(\pStr(n)-1)=1+\frac{1}{\pStr(n)}<2$ by \eqref{Strauss-Polynomial}, for every $p>\pStr(n)$ we
  may choose $q\in(\pStr(n),p]$ with $q<1+\frac{2}{N}$.
  For another, the lower endpoint $\frac{2}{q-1}-N$ for $\kappa$ is positive, and
  $\frac{1}{q}-(\frac{2}{q-1}-N)=-\frac{\gamma(q,n)}{2q(q-1)}>0$, allowing the existence of $\kappa$.
  Especially, we may take $q=p$ when $\pStr(n)<p<1+\frac{2}{N}$.
\end{remark}

\begin{remark}\label{Rem-Cone}
  Near the outgoing light cone, where $|t-r|=O(1)$ as $t\to\infty$, the power $t^{-\frac{n-1}{2}}$ (from
  $\langle r\rangle^{-N}\asymp t^{-N}$ as well as $\langle t-r\rangle^{-\kappa}\asymp 1$) in the
  pointwise bound \eqref{Global-Decay} of Theorem~\ref{Thm-Global} agrees with that in the corresponding
  estimates for radial free waves (see \cite[Theorem~1.1, (1.6)]{Kubo-Kubota=1995a} for odd
  $n\geqslant3$, and \cite[Theorem~1.1(c)]{Karageorgis} for all $n\geqslant4$).
  More generally, in the larger region $\frac{t}{2}\leqslant r\leqslant2t$, the factor
  $\br{t-r}^{-\kappa}$ gives additional decay as $|t-r|$ increases.
\end{remark}

\begin{remark}\label{Rem-Uniqueness}
  Let $u$ be the radial solution in Theorem~\ref{Thm-Global}.
  On each finite interval $[0,T]$, the pointwise bound on $u$ allows us to compare it in $L^2$ with any
  mild solution $v\in L^\infty((0,T)\times\mb R^n)$.
  For every $p>1$ and $t\in[0,T]$, one has
  \begin{align*}
    \big\||u(t,\cdot)|^p-|v(t,\cdot)|^p\big\|_{L^2}
    \leqslant C_p\big(\|u(t,\cdot)\|_{L^\infty}^{p-1}
    +\|v(t,\cdot)\|_{L^\infty}^{p-1}\big)
    \|u(t,\cdot)-v(t,\cdot)\|_{L^2}.
  \end{align*}
  The bound $\|K_1(t-s)\|_{L^2\to L^2}\leqslant t-s$ from Subsection~\ref{Sec-Linear} turns the
  difference in \eqref{Mild-Equation} into an integral inequality for $\|u(t,\cdot)-v(t,\cdot)\|_{L^2}$.
  Gronwall's inequality gives $u=v$ on $[0,T]$.
  When $n=4$, or when $n\geqslant5$ and $p\leqslant\frac{n}{n-4}$, the Sobolev embedding
  $H^2\hookrightarrow L^{2p}$ makes $u\mapsto|u|^p$ locally Lipschitz from $H^2$ to $L^2$.
  Applying \eqref{Local-Linear} to the difference of the nonlinear sources and using Gronwall's
  inequality in $H^2$ gives uniqueness in the full class \eqref{Solution-Class}--\eqref{Mild-Equation}.
  Concerning a related and similar use of a weaker metric to enlarge the range of $p$ in the contraction
  argument, we refer the interested reader to \cite[Section~4.5]{Chen-Nakao}.
\end{remark}

\Needspace{6\baselineskip}
\begin{theorem}[Finite-time blow-up]\label{Thm-Blowup}
  Let $p$ be in the range
  \begin{align*}
    1<p<\pStr(n)\ \ \mbox{for}\ \ n\geqslant4.
  \end{align*}
  If the initial data $(u_0,u_1)\in H^2\times L^2$ are radial, compactly supported and satisfy
  \begin{align}\label{Positive-Mean}
    \int_{\mb R^n}u_1(x)\dd x>0,
  \end{align}
  then the solution to the Cauchy problem \eqref{Main-Problem} blows up in finite time.
\end{theorem}

\begin{remark}\label{Rem-Continuation}
  Let $T_{\max}$ denote the maximal existence time of the solution in Theorem~\ref{Thm-Blowup}.
  Since $T_{\max}<\infty$, the standard continuation criterion for local in-time solutions in
  $H^2\times L^2$ (see Subsection~\ref{Sec-Mass}) can give
  \begin{align*}
    \lim_{t\uparrow T_{\max}}\big(\|u(t,\cdot)\|_{H^2}+\|u_t(t,\cdot)\|_{L^2}\big)=\infty.
  \end{align*}
  Establishing sharp lifespan estimates for $T_{\max}$, determining optimal blow-up rates, and
  characterizing blow-up profiles remain completely open, to the author's knowledge, for the strongly
  damped wave equation \eqref{Main-Problem}.
\end{remark}

Combining Theorems~\ref{Thm-Global} and~\ref{Thm-Blowup}, we conclude that the critical exponent for the
Cauchy problem \eqref{Main-Problem} with radial data is
\begin{align*}
  p_{\mathrm{crit}}(n)=\pStr(n)=\frac{n+1+\sqrt{n^2+10n-7}}{2(n-1)}
  \ \ \text{for}\ \ n\geqslant4 .
\end{align*}
In the limit case $p=\pStr(n)$, the two theorems above leave open in general whether arbitrarily small
data can lead to finite-time blow-up.
In Section~\ref{Sec-Final}, we show that a special choice of small radial data yields a global in-time
solution at $p=\pStr(4)$, which leads us to conjecture small data global in-time existence at
$p=\pStr(n)$ for all $n\geqslant4$.

\section{Global in-time existence for \texorpdfstring{$p>\pStr(n)$}{p > pStr(n)}}\label{Sec-Global}

\subsection{A Sobolev estimate for the Duhamel term}\label{Sec-Linear}

We introduce that the Fourier multipliers $k_0(t,\xi)$ and $k_1(t,\xi)$ of $K_0(t)$ and $K_1(t)$ are the
respective solutions $y=y(t)$ of the second-order ODE
\begin{align*}
  y''(t)+|\xi|^2y'(t)+|\xi|^2y(t)=0
\end{align*}
with $(y(0),y'(0))=(1,0)$ for $k_0$ and $(y(0),y'(0))=(0,1)$ for $k_1$.
For $\xi\ne0$, the standard energy identity shows that
\begin{align*}
  \frac{\mathrm d}{\mathrm dt}\bigl(|y'|^2+|\xi|^2|y|^2\bigr)
  =-2|\xi|^2|y'|^2
  \ \ \Rightarrow\ \ |y'(t)|^2+|\xi|^2|y(t)|^2
  \leqslant |y'(0)|^2+|\xi|^2|y(0)|^2 .
\end{align*}
Since $k_1(0,\xi)=0$, we obtain
\begin{align*}
  |k_0(t,\xi)|\leqslant1,\ \ |\partial_t k_1(t,\xi)|\leqslant1,\ \ |k_1(t,\xi)|\leqslant\int_0^t|\partial_s k_1(s,\xi)|\dd s
  \leqslant t .
\end{align*}
At $\xi=0$, the same bounds follow from $k_0(t,0)=1$ and $k_1(t,0)=t$.
The combination $\partial_t k_1+|\xi|^2k_1$ solves the same ODE as $k_0$ and has initial data $(1,0)$.
Thus, $k_0=\partial_t k_1+|\xi|^2k_1$, and the previous bounds yield
\begin{align*}
  (1+|\xi|^2)|k_1|\leqslant |k_1|+|k_0-\partial_t k_1|\leqslant2+t .
\end{align*}
Moreover, we know from the equation for $k_1$ that
\begin{align*}
  \partial_t k_0=\partial_t^2 k_1+|\xi|^2\partial_t k_1=-|\xi|^2k_1=\partial_tk_1-k_0
  \ \ \Rightarrow\ \ |\partial_t k_0|\leqslant2.
\end{align*}

For $g\in L^2$ and $t\geqslant0$, Plancherel's theorem gives
\begin{align*}
  \|K_1(t)g(\cdot)\|_{H^2}\leqslant(2+t)\|g\|_{L^2}
  \ \ \text{and}\ \ \|\partial_t K_1(t)g(\cdot)\|_{L^2}\leqslant\|g\|_{L^2}.
\end{align*}
For a source term $F=F(t,x)$, we define the corresponding Duhamel term by
\begin{align}\label{Duhamel}
  (\Duh F)(t,x):=\int_0^t K_1(t-s)F(s,x)\dd s .
\end{align}
Fix $T>0$ and assume $F\in L^1([0,T],L^2)$.
Remark that differentiation in \eqref{Duhamel} produces no boundary term because of $K_1(0)=0$.
Using the last upper bounds under the integral and employing dominated convergence for the continuous
multipliers $k_1$ and $\partial_t k_1$, one arrives at
\begin{align*}
  \Duh F\in\ml C([0,T],H^2)\cap\ml C^1([0,T],L^2)
\end{align*}
fulfilling
\begin{align}\label{Local-Linear}
  \sup_{0\leqslant t\leqslant T}
  \bigl(\|(\Duh F)(t,\cdot)\|_{H^2}
  +\|\partial_t(\Duh F)(t,\cdot)\|_{L^2}\bigr)
  \leqslant C(1+T)\int_0^T\|F(s,\cdot)\|_{L^2}\dd s,
\end{align}
where the constant $C>0$ is independent of $T$.

\subsection{A weighted average of the free wave propagator}\label{Sec-Average}

We first introduce the free wave propagator for the initial velocity as follows:
\begin{align*}
  W(a):=\frac{\sin(a|D|)}{|D|}\ \ \mbox{for}\ \ a\geqslant0 .
\end{align*}
Although our problem concerns higher dimensions $n\geqslant4$, we are going to show that in every
dimension $K_1(t)$ can be expressed as a weighted average of $W(a)$ with the same weight obtained from
the 3D velocity kernel.
Concerning the 3D velocity kernel $G_1^{(3)}$ of the strongly damped wave equation (cf. \cite{Chen}) at
radius $a$, let us set
\begin{align*}
  \mu_a(t):=4\pi aG_1^{(3)}(t,a)=4\pi a\left.\ml F^{-1}_{\xi\to x}\big(k_1(t,\xi)\big)\right|_{|x|=a}
  \ \ \mbox{for}\ \ a>0 .
\end{align*}
By \cite[Lemmas~4.1--4.2, (4.1), (4.3)--(4.4)]{Chen}, we have
\begin{align}\label{Average-Density}
  \mu_a(t)\geqslant0
  \ \ \mbox{and}\ \ \int_0^\infty\mathrm e^{-zt}\mu_a(t)\dd t
  =\frac{\mathrm e^{-a\psi(z)}}{1+z}\ \ \mbox{for}\ \ z>0,
\end{align}
where $\psi(z):=\frac{z}{\sqrt{1+z}}$ for $\operatorname{Re}z\geqslant0$, with the principal square root.

\Needspace{5\baselineskip}
\begin{lemma}\label{Lem-Free-Wave-Average}
  Let $n\geqslant1$ and $g\in L^2$.
  Then, it holds that
  \begin{align}\label{Free-Wave-Average}
    K_1(t)g(\cdot)=\int_0^\infty\mu_a(t)W(a)g(\cdot)\dd a
    \ \ \mbox{in}\ \ L^2 .
  \end{align}
\end{lemma}

\begin{proof}
  Denote the right-hand side of \eqref{Free-Wave-Average} by $w(t,\cdot)$.
  Since $\mu_a(t)\geqslant0$ and $\|W(a)g(\cdot)\|_{L^2}\leqslant a\|g\|_{L^2}$, \eqref{Average-Density}
  and the identity $\int_0^\infty a\mathrm e^{-\lambda a}\dd a=\lambda^{-2}$ for $\lambda>0$ derive
  \begin{align*}
    \int_0^\infty\mathrm e^{-zt}\int_0^\infty
    \mu_a(t)\|W(a)g(\cdot)\|_{L^2}\dd a\dd t
    \leqslant\frac{\|g\|_{L^2}}{1+z}
    \int_0^\infty a\mathrm e^{-a\psi(z)}\dd a
    =\frac{\|g\|_{L^2}}{z^2}.
  \end{align*}
  Thus, $w(t,\cdot)$ is well defined in $L^2$.
  Applying its Laplace transform with respect to $t$ and Fourier transform with respect to $x$, we obtain
  from Fubini's theorem and \eqref{Average-Density} that
  \begin{align*}
    \widehat{\widetilde w}(z,\xi)=\frac{\widehat g(\xi)}{1+z}\int_0^\infty\mathrm e^{-a\psi(z)}
    \frac{\sin(a|\xi|)}{|\xi|}\dd a .
  \end{align*}
  When $\xi\ne0$ (still holds at $\xi=0$ by continuity), the last integral is computed via
  \begin{align*}
    \frac{1}{|\xi|}\operatorname{Im}\int_0^\infty
    \mathrm e^{-a(\psi(z)-i|\xi|)}\dd a
    =\frac{1}{|\xi|}\operatorname{Im}\frac{1}{\psi(z)-i|\xi|}
    =\frac{1}{[\psi(z)]^2+|\xi|^2}.
  \end{align*}
  Substituting the ansatz $\psi(z)=\frac{z}{\sqrt{1+z}}$, one finds
  \begin{align*}
    \widehat{\widetilde w}(z,\xi)
    =\frac{\widehat g(\xi)}{z^2+(1+z)|\xi|^2}.
  \end{align*}

  For the left-hand side of \eqref{Free-Wave-Average}, the spatial Fourier transform of $K_1(t)g(\cdot)$
  is $k_1(t,\xi)\widehat g(\xi)$.
  Taking the Laplace transform in $t$ of the equation for $k_1$ in Subsection~\ref{Sec-Linear} and using
  $k_1(0,\xi)=0$ and $\partial_t k_1(0,\xi)=1$, we obtain
  \begin{align*}
    \widetilde k_1(z,\xi)=\frac{1}{z^2+(1+z)|\xi|^2}
    \ \ \mbox{for}\ \ z>0 .
  \end{align*}
  The same denominator $z^2+(1+z)|\xi|^2$ therefore occurs in both transforms, and
  \begin{align*}
    \widehat{\widetilde w}(z,\xi)
    =\widetilde k_1(z,\xi)\widehat g(\xi)
    =\int_0^\infty\mathrm e^{-zt}\widehat{K_1(t)g}(\xi)\dd t .
  \end{align*}
  Injectivity of the spatial Fourier transform leads to
  \begin{align*}
    \widetilde w(z,\cdot)
    =\int_0^\infty\mathrm e^{-zt}K_1(t)g(\cdot)\dd t
    \ \ \mbox{in}\ \ L^2\ \ \mbox{for}\ \ z>0 .
  \end{align*}

  Since $\|K_1(t)g(\cdot)\|_{L^2}\leqslant t\|g\|_{L^2}$, both sides of \eqref{Free-Wave-Average} are
  integrable in $L^2$ against $\mathrm e^{-zt}\dd t$ for every $z>0$.
  The uniqueness theorem for the $L^2$-valued Laplace transform
  \cite[Theorem~1.7.3]{Arendt-Batty-Hieber-Neubrander} then gives $w(t,\cdot)=K_1(t)g(\cdot)$ for almost
  every $t>0$, which proves \eqref{Free-Wave-Average}.
\end{proof}

Applying \eqref{Free-Wave-Average} to $K_1(t-s)$ in the Duhamel formula \eqref{Duhamel} introduces the
factor $\mu_a(t-s)$.
In order to control this additional weight, the following lemma estimates its integral in $s$ against the
characteristic weight $\br{s-\rho}^{-\theta}$.

\begin{lemma}[Time weight average of the characteristic weight]\label{Lem-Time-Weight}
  For $0<\theta<1$, there exists $C_\theta>0$ such that
  \begin{align}\label{Time-Weight}
    \int_0^t \mu_a(t-s)\br{s-\rho}^{-\theta}\dd s
    \leqslant C_\theta\br{t-a-\rho}^{-\theta}
  \end{align}
  for all $t,\rho\geqslant0$ and $a>0$.
\end{lemma}

\begin{proof}
  For each fixed $a>0$, we have $\mu_a\in\ml C(0,\infty)$ by \cite[Lemma~4.2]{Chen}.
  We extend $\mu_a(t)=0$ for $t\leqslant0$.
  Letting $z\downarrow0$ in \eqref{Average-Density}, we obtain $\int_{\mb R}\mu_a(t)\dd t=1$ by
  monotone convergence.

  We first estimate $\mu_a(t)$ uniformly in $a$, by proving
  \begin{align}\label{Density-Decay}
    |\sigma|\mu_a(a+\sigma)\leqslant C
    \ \ \mbox{for}\ \ a>0,\ \sigma\in\mb R .
  \end{align}
  Let $m_a$ denote the Fourier transform of $\sigma\mapsto\mu_a(a+\sigma)$.
  Setting $t=a+\sigma$ and recalling that $\mu_a(t)=0$ for $t\leqslant 0$, we obtain
  \begin{align*}
    m_a(\eta)
    =\int_{\mb R}\mathrm e^{-i\eta\sigma}\mu_a(a+\sigma)\dd\sigma
    =\mathrm e^{ia\eta}\int_0^\infty\mathrm e^{-i\eta t}\mu_a(t)\dd t .
  \end{align*}
  The identity in \eqref{Average-Density} extends to $\operatorname{Re}z>0$ by analytic continuation for
  dealing with $z=\varepsilon+i\eta$ next.
  For fixed $a>0$, via a dominated convergence argument, we may arrive at
  \begin{align*}
    m_a(\eta)=\mathrm e^{ia\eta}\lim_{\varepsilon\downarrow0}
    \widetilde{\mu}_a(\varepsilon+i\eta)
    =\frac{\exp[-a(\psi(i\eta)-i\eta)]}{1+i\eta}.
  \end{align*}
  Considering $1+i\eta=\sqrt{1+\eta^2}\,\mathrm e^{i\arctan\eta}$ and taking the principal square root,
  we obtain
  \begin{align*}
    \operatorname{Re}\psi(i\eta)
    =\operatorname{Re}\!\left(i\eta(1+\eta^2)^{-\frac{1}{4}}
    \mathrm e^{-\frac{i}{2}\arctan\eta}\right)
    =|\eta|(1+\eta^2)^{-\frac{1}{4}}
    \sin\!\left(\frac{1}{2}\arctan|\eta|\right).
  \end{align*}
  The last expression is positive for $\eta\ne0$ and is asymptotic to $\frac{|\eta|^2}{2}$ as $\eta\to0$
  and to $\frac{|\eta|^{\frac{1}{2}}}{\sqrt2}$ as $|\eta|\to\infty$.
  In other words, $\operatorname{Re}\psi(i\eta)\asymp\min\{|\eta|^2,|\eta|^{\frac{1}{2}}\}$.
  A further differentiation implies
  \begin{align*}
    \psi'(z)=\frac{1}{2}(2+z)(1+z)^{-\frac{3}{2}}
    \ \ \Rightarrow\ \ |\psi'(i\eta)-1|\lesssim \min\{|\eta|,1\},
  \end{align*}
  where we used the expansion $\psi'(i\eta)=1-i\eta+O(|\eta|^2)$ for $|\eta|\ll 1$ and $|\psi'(i\eta)|<1$
  for all $\eta\ne0$.
  Now, recalling $|m_a(\eta)|=\frac{\mathrm e^{-a\operatorname{Re}\psi(i\eta)}}{\sqrt{1+\eta^2}}$, we
  directly compute
  \begin{align*}
    |m_a'(\eta)|&=\left|-i\left(\frac{1}{1+i\eta}+a\big(\psi'(i\eta)-1\big)\right)m_a(\eta)\right|\\
    &\leqslant\frac{1}{1+\eta^2}+\frac{a|\psi'(i\eta)-1|}{\sqrt{1+\eta^2}}\,\mathrm e^{-a\operatorname{Re}\psi(i\eta)}\\
    &\lesssim\langle\eta\rangle^{-2}+a\langle\eta\rangle^{-1}\min\{|\eta|,1\}\,
    \mathrm e^{-ca\min\{|\eta|^2,|\eta|^{\frac12}\}}.
  \end{align*}
  We next separate the integral into the low-frequency and high-frequency parts to arrive at
  \begin{align*}
    \|m_a'\|_{L^1}
    &\lesssim 1+\int_0^1a\eta\,\mathrm e^{-ca\eta^2}\dd\eta
    +\int_1^\infty\frac{a}{\eta}\,\mathrm e^{-ca\sqrt{\eta}}\dd\eta\\
    &\lesssim 1+\int_0^a\mathrm e^{-c\lambda}\dd\lambda
    +\int_a^\infty\mathrm e^{-c\lambda}\dd\lambda\\
    &\lesssim1
  \end{align*}
  uniformly in $a>0$.
  \enlargethispage{\baselineskip}
  Analogously, from
  $|m_a(\eta)|\lesssim\langle\eta\rangle^{-1}\,\mathrm e^{-ca\min\{|\eta|^2,|\eta|^{\frac12}\}}$, the
  next $L^1$ property holds:
  \begin{align*}
    \|m_a\|_{L^1}&\lesssim\int_0^1\mathrm e^{-ca\eta^2}\,\mathrm d\eta
    +\int_1^\infty\frac{1}{\eta}\,\mathrm e^{-ca\sqrt{\eta}}\,\mathrm d\eta\\
    &\lesssim 1+\frac{\mathrm e^{-ca}}{ca}<\infty
  \end{align*}
  for each fixed $a>0$.
  Since $\mu_a$ is continuous on $(0,\infty)$ and vanishes on $(-\infty,0)$, Fourier inversion indicates
  \begin{align*}
    \mu_a(a+\sigma)=\frac{1}{2\pi}\int_{\mb R}\mathrm e^{i\eta\sigma}m_a(\eta)\dd\eta
    \ \ \mbox{for}\ \ \sigma\ne-a .
  \end{align*}
  Concerning $\sigma<-a$, the last integral vanishes.
  Letting $\sigma\uparrow-a$ and applying a dominated convergence argument, we may obtain the same
  identity at $\sigma=-a$ with $\mu_a(0)=0$.
  With the aid of $i\sigma\mathrm e^{i\eta\sigma}=\partial_\eta\mathrm e^{i\eta\sigma}$ in Fourier
  inversion and integrating by parts, we obtain
  \begin{align*}
    |\sigma|\mu_a(a+\sigma)
    &=\frac{1}{2\pi}\left|\int_{\mb R}
    \bigl(\partial_\eta\mathrm e^{i\eta\sigma}\bigr)m_a(\eta)\dd\eta\right|\\
    &=\frac{1}{2\pi}\left|\int_{\mb R}
    \mathrm e^{i\eta\sigma}m_a'(\eta)\dd\eta\right|\\
    &\leqslant\frac{1}{2\pi}\|m_a'\|_{L^1}\lesssim1,
  \end{align*}
  where the boundary term vanishes since $m_a(\eta)\to0$ as $|\eta|\to\infty$.
  This justifies \eqref{Density-Decay}.

  To prove \eqref{Time-Weight}, let $y:=t-a-\rho$.
  The change of variables $\sigma=t-s-a$ gives
  \begin{align*}
    \int_0^t\mu_a(t-s)\br{s-\rho}^{-\theta}\dd s
    =\int_{-a}^{t-a}\mu_a(a+\sigma)\br{y-\sigma}^{-\theta}\dd\sigma .
  \end{align*}
  If $|y|\leqslant1$, then $1\asymp \br{y}^{-\theta}$ and
  \begin{align*}
    \int_{-a}^{t-a}\mu_a(a+\sigma)\br{y-\sigma}^{-\theta}\dd\sigma
    &\leqslant\int_{-a}^{t-a}\mu_a(a+\sigma)\dd\sigma
    \leqslant\int_{\mb R}\mu_a(a+\sigma)\dd\sigma=1 .
  \end{align*}
  Suppose now that $|y|>1$.
  Using \eqref{Density-Decay}, we obtain
  \begin{align*}
    &\int_{-a}^{t-a}\mu_a(a+\sigma)\br{y-\sigma}^{-\theta}\dd\sigma
    \leqslant\int_{\mb R}\mu_a(a+\sigma)\br{y-\sigma}^{-\theta}\dd\sigma\\
    &\qquad\leqslant\int_{|y-\sigma|\leqslant\frac{|y|}{2}}
    \underbrace{\mu_a(a+\sigma)}_{\lesssim|\sigma|^{-1}\leqslant2|y|^{-1}}
    \br{y-\sigma}^{-\theta}\dd\sigma+\int_{|y-\sigma|>\frac{|y|}{2}}\mu_a(a+\sigma)
    \underbrace{\br{y-\sigma}^{-\theta}}_{\lesssim\br{y}^{-\theta}}\dd\sigma\\
    &\qquad\lesssim |y|^{-1}\int_{-\frac{|y|}{2}}^{\frac{|y|}{2}}\br{\eta}^{-\theta}\dd\eta
    +\br{y}^{-\theta}\int_{\mb R}\mu_a(a+\sigma)\dd\sigma\\
    &\qquad\lesssim_\theta\br{y}^{-\theta},
  \end{align*}
  thanks to $0<\theta<1$.
  This proves \eqref{Time-Weight}.
\end{proof}

\subsection{The radial Duhamel estimate}\label{Sec-Radial-Estimate}

For a radial initial velocity $g=g(r)$, we express the free wave solution appearing in
\eqref{Free-Wave-Average} as
\begin{align}\label{NEW-1}
  W(a)g(r)=\int_0^\infty K(r,a;\rho)g(\rho)\dd\rho ,
\end{align}
where $K(r,a;\rho)$ is the radial integral kernel of $W(a)$ introduced in \cite[(1.2)]{DMO} and vanishes
for $a<|r-\rho|$ by \cite[(1.3) and p.~1547]{DMO}.
Substituting the above representation into \eqref{Free-Wave-Average}, a double integral with respect to
$a$ and $\rho$ arises.
For fixed $r>0$, we shall integrate first along the free wave characteristics $a+\rho=\mathrm{const.}$ as
in \cite[Section~4, (4.28)]{Takamura-Wakasa}.
Let us take
\begin{align}\label{Characteristic-Coordinates}
  \beta:=\frac{a+\rho-r}{2}\ \ \Rightarrow\ \ a=r+2\beta-\rho,
\end{align}
so that $\dd a\dd\rho=2\dd\beta\dd\rho$ holds.
For $\rho>0$, one further has the following equivalence:
\begin{align*}
  a\geqslant|r-\rho|\ \ \Leftrightarrow\ \ \beta\geqslant0\ \ \mbox{and}\ \ 0<\rho\leqslant r+\beta .
\end{align*}

For $q,\kappa$ as in Theorem~\ref{Thm-Global}, the $q$-th power of the decay factor in
\eqref{Global-Decay} at $(s,\rho)$ is $\br{\rho}^{-Nq}\br{s-\rho}^{-q\kappa}$.
An application of \eqref{Time-Weight} with $\theta=q\kappa$ gives the time decay factor
$\br{t-r-2\beta}^{-q\kappa}$ from $\br{s-\rho}^{-q\kappa}$.
We next estimate the radial kernel integral over $(0,r+\beta]$ with the previously generated factor
$\br{\rho}^{-Nq}$ uniformly in $r$, keeping its rate in $\beta$ for the later integration.

\Needspace{5\baselineskip}
\begin{lemma}[Radial wave kernel along a characteristic]\label{Lem-Characteristic}
  Let $n\geqslant4$ and $1<N(q-1)<N+1$.
  Then, it holds that
  \begin{align}\label{Characteristic-Spatial}
    \int_0^{r+\beta}r^N|K(r,r+2\beta-\rho;\rho)|\br{\rho}^{-Nq}\dd\rho
    \lesssim\br{\beta}^{1-N(q-1)}
    \ \ \mbox{for}\ \ r,\beta>0 .
  \end{align}
\end{lemma}
\begin{remark}
  For $q>1$ and $n\geqslant4$, one notices the following inclusion:
  \begin{align*}
    \left\{q<1+\frac{2}{N}\right\}
    \cap\left\{\frac{2}{q-1}-N<\frac{1}{q}\right\}
    \subsetneq\big\{1<N(q-1)<N+1\big\},
  \end{align*}
  namely, any $q$ as in Theorem~\ref{Thm-Global} fulfills the assumption of
  Lemma~\ref{Lem-Characteristic}.
\end{remark}

\begin{proof}
  The regions $a>r+\rho$ and $a<r+\rho$ distinguished in the radial kernel estimates of
  \cite[(1.3) and Lemma~4.1(i)--(iii)]{DMO} correspond to $\rho<\beta$ and $\rho>\beta$, respectively,
  since \eqref{Characteristic-Coordinates} gives $a-(r+\rho)=2(\beta-\rho)$.
  To prove \eqref{Characteristic-Spatial}, we first show for $\rho\in(0,r+\beta)$ that
  \begin{align}\label{Free-Radial-Kernel}
    \left(\frac{r}{\rho}\right)^N |K(r,r+2\beta-\rho;\rho)|
    \lesssim
    \begin{cases}
      \displaystyle\left(\frac{\rho}{\beta}\right)^N
      \left(1+\log\frac{\beta}{\beta-\rho}\right)
      &\mbox{if}\ \ 0<\rho<\beta,\\[8pt]
      \displaystyle 1+\log\frac{\rho}{\rho-\beta}
      &\mbox{if}\ \ \beta<\rho<r+\beta .
    \end{cases}
  \end{align}
  \begin{itemize}
    \item \textbf{Odd $n$.}
      By \cite[(1.3)]{DMO}, the kernel vanishes for $0<\rho<\beta$, and the boundedness of the Legendre
      polynomial on $[-1,1]$ gives $|K(r,a;\rho)|\lesssim(\frac{\rho}{r})^N$ for $\beta<\rho<r+\beta$.
    \item \textbf{Even $n$.}
      For $0<\rho<\beta$, we apply \cite[Lemma~4.1(iii), (4.2)]{DMO} and estimate the power and
      logarithmic factors via
      \begin{align*}
        \frac{4r\rho}{a^2-(r-\rho)^2}
        &=\frac{r\rho}{\beta(r+\beta-\rho)}\leqslant\frac{\rho}{\beta},\\
        \frac{a^2-(r-\rho)^2}{a^2-(r+\rho)^2}
        &=1+\frac{r\rho}{(\beta-\rho)(r+\beta)}\leqslant1+\frac{\rho}{\beta-\rho}=\frac{\beta}{\beta-\rho}.
      \end{align*}
      This justifies the first branch of \eqref{Free-Radial-Kernel}.
      For $\rho>\beta$, \eqref{Characteristic-Coordinates} addresses $a-r=2\beta-\rho$.
      On $\rho>2\beta$ we have $a<r$, so \cite[Lemma~4.1(i)]{DMO} gives
      $|K(r,a;\rho)|\lesssim(\frac{\rho}{r})^N$.
      On $\beta<\rho<2\beta$ we have $a>r$ and estimate the logarithmic factor in
      \cite[Lemma~4.1(ii)]{DMO} by using
      \begin{align*}
        \frac{4r\rho}{(r+\rho)^2-a^2}
        =\frac{r\rho}{(\rho-\beta)(r+\beta)}\leqslant\frac{\rho}{\rho-\beta}.
      \end{align*}
      This completes the second branch of \eqref{Free-Radial-Kernel}.
  \end{itemize}

  For $\beta\geqslant1$, multiplying \eqref{Free-Radial-Kernel} by $\rho^N\br{\rho}^{-Nq}$, we integrate
  separately on either side of $\rho=\beta$ and set $\rho=\beta\eta$ in both integrals, giving
  \begin{align*}
    &\int_0^{r+\beta}r^N|K(r,r+2\beta-\rho;\rho)|\br{\rho}^{-Nq}\dd\rho\\
    &\enspace\lesssim\int_0^\beta \rho^N\br{\rho}^{-Nq}
    \left(\frac{\rho}{\beta}\right)^N
    \left(1+\log\frac{\beta}{\beta-\rho}\right)\mathrm{d}\rho+\int_\beta^{r+\beta}\rho^N\br{\rho}^{-Nq}
    \left(1+\log\frac{\rho}{\rho-\beta}\right)\mathrm{d}\rho\\
    &\enspace\lesssim\beta^{1-N(q-1)}
    \left[\int_0^1\eta^{N-N(q-1)}
    \left(1+\log\frac{1}{1-\eta}\right)\mathrm{d}\eta+\int_1^{1+\frac{r}{\beta}}\eta^{-N(q-1)}
    \left(1+\log\frac{\eta}{\eta-1}\right)\mathrm{d}\eta\right]\\
    &\enspace\lesssim\br{\beta}^{1-N(q-1)} .
  \end{align*}
  Let us explain the validity of the last inequality.
  Extending the second integral to $(1,\infty)$ deduces a bound independent of $r$, for the sake of both
  singularities at $\eta=1$ being logarithmic (somehow be absorbed by polynomial factors) and the
  restrictions $N-N(q-1)>-1$ as well as $N(q-1)>1$ guaranteeing integrability, respectively, at $0$
  and $\infty$.

  For $0<\beta\leqslant1$, we estimate separately the contributions from $\rho\leqslant2\beta$
  and $\rho>2\beta$.
  On $(0,2\beta]$, the logarithmic factors in \eqref{Free-Radial-Kernel} are bounded by
  $1+\log\frac{2\beta}{|\rho-\beta|}$ on their respective intervals, and $\rho^N\leqslant(2\beta)^N$.
  For $\rho>2\beta$, it is trivial that $\frac{\rho}{\rho-\beta}\leqslant2$.
  As a consequence, the last analysis implies
  \begin{align*}
    &\int_0^{r+\beta}r^N|K(r,r+2\beta-\rho;\rho)|\br{\rho}^{-Nq}\dd\rho\\
    &\qquad\lesssim\beta^N\int_0^{2\beta}
    \left(1+\log\frac{2\beta}{|\rho-\beta|}\right)\mathrm{d}\rho
    +\int_0^\infty\br{\rho}^{-N(q-1)}\dd\rho\\
    &\qquad=\beta^{N+1}\int_0^2\left(1+\log\frac{2}{|\eta-1|}\right)\mathrm{d}\eta
    +\frac{1}{N(q-1)-1}\\
    &\qquad\lesssim1\asymp\br{\beta}^{1-N(q-1)},
  \end{align*}
  in which we considered $N(q-1)>1$ and the integrability of the logarithmic singularity at $\eta=1$.
  This finishes the proof of \eqref{Characteristic-Spatial}.
\end{proof}

Let us recall $N=\frac{n-1}{2}$ with $n\geqslant4$.
As in Theorem~\ref{Thm-Global}, we take $q$ and $\kappa$ such that
\begin{align}\label{Weighted-Parameters}
  \pStr(n)<q\leqslant p,\ \ q<1+\frac{2}{N}
  \ \ \mbox{and}\ \ \frac{2}{q-1}-N\leqslant\kappa<\frac{1}{q}.
\end{align}
Strongly motivated by the weighted estimates in \cite[Section 4.1]{Chen-Reissig}, we are going to
introduce the factor \(\langle t-r\rangle^\kappa\) to measure decay away from the forward light cone
$|x|=t$ (see also Remark~\ref{Rem-Cone}).
We define the weight $\omega_\kappa=\omega_\kappa(t,r)$ with $r=|x|$, as well as the space-time
$L^\infty$-norm via
\begin{align*}
  \omega_\kappa(t,r):=\br{r}^N\br{t-r}^\kappa
  \ \ \mbox{and}\ \ \|f\|_\infty:=\esssup_{t\geqslant0}
  \|f(t,\cdot)\|_{L^\infty} .
\end{align*}
\begin{remark}\label{Rem-Weighted-Space}
  We notice the next two facts.
  \begin{itemize}
    \item
      Concerning the Cauchy problem for
      \begin{align*}
        U_{tt}-\Delta U+2w(r)U_t+V(r)U=|U|^p
        \ \ \mbox{in}\ \ \mb R^3,
      \end{align*}
      a similar weight $\br{r}^2\br{t-r}^{2p-3}$ for $U$ was taken in \cite[(4.6)]{GKW}, which has the
      same form as $\omega_\kappa$ when $n=5$.
      However, $p(2p-3)>1$ for $p>\pStr(5)$, whereas $q\kappa<1$ in \eqref{Weighted-Parameters}.
    \item
      The radial $\omega_\kappa$-weighted $L^\infty_{t,x}$ space endowed with the norm
      $\|\omega_\kappa f\|_\infty$ is a Banach space.
      Moreover, it is continuously embedded into $L^\infty((0,\infty)\times\mb R^n)$ due to
      $\omega_\kappa\geqslant1$.
  \end{itemize}
\end{remark}

\begin{prop}[Weighted estimate for the radial Duhamel term]\label{Prop-Weighted}
  Let $n\geqslant4$ and assume \eqref{Weighted-Parameters}.
  For every measurable source $F=F(t,x)$ that is radial in $x$ and satisfies
  $\|\omega_\kappa^qF\|_\infty<\infty$, the Duhamel term defined in \eqref{Duhamel} satisfies the next
  weighted $L^{\infty}_{t,x}$--$L^{\infty}_{t,x}$ estimate:
  \begin{align}\label{Weighted-Duhamel}
    \|\omega_\kappa\Duh F\|_\infty\leqslant C\|\omega_\kappa^qF\|_\infty,
  \end{align}
  where $C$ depends only on $n,q$ and $\kappa$.
\end{prop}

\begin{proof}
  \textbf{A pointwise estimate for $r^N\Duh F$.}
  We first take a smooth compactly supported source $F$, radial in $x$, with
  $\|\omega_\kappa^qF\|_\infty\leqslant1$ (we will treat measurable radial sources with
  $\|\omega_\kappa^qF\|_\infty<\infty$ at the end of the proof).
  In other words,
  \begin{align*}
    |F(s,\rho)|\leqslant\br{\rho}^{-Nq}\br{s-\rho}^{-q\kappa}
    \ \ \mbox{for}\ \ s,\rho\geqslant0 .
  \end{align*}
  According to the representations \eqref{Duhamel}, \eqref{Free-Wave-Average} as well as \eqref{NEW-1},
  recalling $\mu_a\geqslant0$ and $K(r,a;\rho)=0$ for $a<|r-\rho|$, we estimate
  \begin{align*}
    r^N|\Duh F(t,r)|
    &=r^N\left|\int_0^t\int_0^\infty\mu_a(t-s)
    \int_0^\infty K(r,a;\rho)F(s,\rho)\dd\rho\dd a\dd s\right|\\
    &\leqslant\int_0^\infty\int_{|r-\rho|}^\infty
    r^N|K(r,a;\rho)|\br{\rho}^{-Nq}
    \left(\int_0^t\mu_a(t-s)\br{s-\rho}^{-q\kappa}\dd s\right)\mathrm{d} a\dd\rho\\
    &\lesssim\int_0^\infty\int_{|r-\rho|}^\infty
    r^N|K(r,a;\rho)|\br{\rho}^{-Nq}\br{t-a-\rho}^{-q\kappa}\dd a\dd\rho
  \end{align*}
  for $(t,r)\in(0,\infty)^2$, where we used \eqref{Time-Weight} in the last chain since $0<q\kappa<1$ by
  \eqref{Weighted-Parameters}.

  Considering $\beta$ as in \eqref{Characteristic-Coordinates}, the integration region becomes
  $\beta\geqslant0$, $0<\rho\leqslant r+\beta$ as we have shown.
  Notice that $t-a-\rho=t-r-2\beta$.
  By Remark~\ref{Rem-Parameters} and \eqref{Weighted-Parameters},
  \begin{align*}
    1<N(\pStr(n)-1)=1+\frac{1}{\pStr(n)}<N(q-1)<2 .
  \end{align*}
  Because of $2<N+1$ for $n\geqslant4$, we are able to apply Lemma~\ref{Lem-Characteristic} to the
  previous inner integral for each $\beta>0$.
  That is to say,
  \begin{align}\label{Characteristic-Integral}
    r^N|\Duh F(t,r)|
    &\lesssim\int_0^\infty\br{t-r-2\beta}^{-q\kappa}
    \int_0^{r+\beta}r^N|K(r,r+2\beta-\rho;\rho)|
    \br{\rho}^{-Nq}\dd\rho\dd\beta\notag\\
    &\lesssim\int_0^\infty\br{\beta}^{1-N(q-1)}
    \br{t-r-2\beta}^{-q\kappa}\dd\beta .
  \end{align}

  Setting $2\beta=\br{t-r}\eta$, we obtain by the triangle inequality
  \begin{align*}
    \br{t-r}|1-\eta|&=|\br{t-r}-2\beta|
    \leqslant1+\big||t-r|-2\beta\big|\\
    &\leqslant\br{t-r-2\beta}.
  \end{align*}
  Since $\br{\beta}^{1-N(q-1)}\leqslant\beta^{1-N(q-1)}$ from $1<N(q-1)$, it follows that
  \begin{align*}
    \text{RHS of \eqref{Characteristic-Integral}}
    \lesssim\br{t-r}^{2-N(q-1)-q\kappa}
    \int_0^\infty\eta^{1-N(q-1)}|1-\eta|^{-q\kappa}\dd\eta .
  \end{align*}
  The conditions $N(q-1)<2$ and $q\kappa<1$ state integrability at $\eta=0$ and $\eta=1$, respectively.
  Moreover, the lower bound $\kappa\geqslant\frac{2}{q-1}-N$ in \eqref{Weighted-Parameters} addresses
  \begin{align*}
    2-N(q-1)-q\kappa=2-(q-1)(N+\kappa)-\kappa\leqslant-\kappa<0 .
  \end{align*}
  Hence, the integrand is $O(\eta^{-1-\kappa})$ as $\eta\to\infty$, and its prefactor is at
  most $\br{t-r}^{-\kappa}$.
  By Remark~\ref{Rem-Parameters}, the decay condition $\kappa\geqslant\frac{2}{q-1}-N$ is compatible with
  the integrability condition $q\kappa<1$ precisely when $q>\pStr(n)$.
  It follows from \eqref{Characteristic-Integral} that
  \begin{align}\label{Radial-Singular}
    |\Duh F(t,r)|\lesssim r^{-N}\br{t-r}^{-\kappa}
    \ \ \mbox{for}\ \ (t,r)\in(0,\infty)^2 .
  \end{align}

  \textbf{The weighted estimate on the ball $B_1$.}
  For $r\geqslant1$, \eqref{Radial-Singular} gives the desired bound due to $r\asymp\br{r}$.
  For $r=|x|\leqslant1$, we know $\br{r}\asymp1$ and $\br{t-r}\asymp\br{t}$, so it remains to prove
  \begin{align*}
    \|\Duh F(t,\cdot)\|_{L^\infty(B_1)}\lesssim\br{t}^{-\kappa}
    \ \ \mbox{for}\ \ t>0 .
  \end{align*}
  Let us choose a real-valued radial cutoff $\chi\in\ml C_0^\infty$ such that $\chi(\xi)=1$ for
  $|\xi|\leqslant\frac{1}{2}$, and $\chi(\xi)=0$ for $|\xi|\geqslant2$.
  Set $P_0:=\chi(D)$ and $P_1:=I-P_0$.
  Denoting $\check\chi:=\ml F^{-1}\chi$, we may write
  \begin{align*}
    P_0g=\ml F^{-1}(\chi\widehat g)=\check\chi*g .
  \end{align*}
  \begin{itemize}
    \item \emph{Low frequencies.}
      Obviously, one has
      \begin{align}\label{Weight-Product}
        \br{t}\leqslant1+|t-\rho|+\rho\leqslant\br{t-\rho}\br{\rho}
        \ \ \mbox{for}\ \ t,\rho\geqslant0 .
      \end{align}
      For $r=|x|\leqslant1$, convolution and \eqref{Radial-Singular} give
      \begin{align*}
        \br{t}^\kappa|P_0\Duh F(t,x)|
        &\lesssim\int_{\mb R^n}|\check\chi(x-y)|\,|y|^{-N}
        \frac{\br{t}^\kappa}{\br{t-|y|}^\kappa}\dd y\\
        &\leqslant\int_{\mb R^n}|\check\chi(x-y)|\,|y|^{-N}\br{y}^\kappa\dd y ,
      \end{align*}
      where we used \eqref{Weight-Product} with $\rho=|y|$.
      Recalling $\kappa<\frac{1}{q}<1<N$ by \eqref{Weighted-Parameters} and $n\geqslant4$, the factor
      $|y|^{-N}\br{y}^\kappa$ is bounded for $|y|>1$.
      Splitting the last integral at $|y|=1$ derives
      \begin{align*}
        \br{t}^\kappa|P_0\Duh F(t,x)|
        &\lesssim\|\check\chi\|_{L^\infty}\int_{|y|\leqslant1}|y|^{-N}\dd y
        +\int_{|y|>1}|\check\chi(x-y)|\dd y\\
        &\lesssim\|\check\chi\|_{L^\infty}\int_0^1\rho^{n-1-N}\dd\rho
        +\|\check\chi\|_{L^1}\\
        &\lesssim1 ,
      \end{align*}
      since $N<n$ and $\check\chi$ is a Schwartz function belonging to $L^1\cap L^{\infty}$.

    \item \emph{High frequencies.}
      The $L^1$--$L^1$ case of \cite[Theorem~2, first estimate with $A=B=-\Delta$]{DAbbicco} and duality
      for the real and even multiplier of $P_1K_1(\tau)$ give
      \begin{align*}
        \|P_1K_1(\tau)\|_{L^\infty\to L^\infty}
        =\|P_1K_1(\tau)\|_{L^1\to L^1}\lesssim\mathrm e^{-c\tau}.
      \end{align*}
      According to $0<\kappa<N$ and $q>1$, and using \eqref{Weight-Product} for $s,\rho$, we obtain
      \begin{align*}
        |F(s,\rho)|\leqslant\br{\rho}^{-Nq}\br{s-\rho}^{-q\kappa}
        \leqslant\big(\br{\rho}\br{s-\rho}\big)^{-\kappa}
        \leqslant\br{s}^{-\kappa}.
      \end{align*}
      From \eqref{Duhamel} and \eqref{Weight-Product} with $\rho=s$, one concludes
      \begin{align*}
        \br{t}^\kappa\|P_1\Duh F(t,\cdot)\|_{L^\infty}
        &=\br{t}^\kappa\left\|\int_0^t P_1K_1(t-s)F(s,\cdot)\dd s
        \right\|_{L^\infty}\\
        &\lesssim\int_0^t\mathrm e^{-c(t-s)}
        \frac{\br{t}^\kappa}{\br{s}^\kappa}\dd s
        \leqslant\int_0^t\mathrm e^{-c(t-s)}\br{t-s}^\kappa\dd s\\
        &\lesssim1 .
      \end{align*}
  \end{itemize}
  Combining the two derived frequency estimates on the ball $B_1$, we find
  \begin{align*}
    \omega_\kappa(t,r)|\Duh F(t,x)|
    \lesssim\br{t}^\kappa\big(|P_0\Duh F(t,x)|+|P_1\Duh F(t,x)|\big)\lesssim1 .
  \end{align*}
  Together with \eqref{Radial-Singular} for $r\geqslant1$, this proves \eqref{Weighted-Duhamel} for
  smooth compactly supported radial sources by homogeneity, replacing $F$ by
  $\frac{F}{\|\omega_\kappa^qF\|_\infty}$.

  \textbf{Extension to measurable radial sources.}
  For a measurable radial source $F$ with $\|\omega_\kappa^qF\|_\infty<\infty$, polar coordinates and
  $N(q-1)>1$ lead to
  \begin{align}\label{Source-L2}
    \esssup_{s\geqslant0}\|F(s,\cdot)\|_{L^2}
    &\leqslant\|\omega_\kappa^qF\|_\infty
    \|\br{x}^{-Nq}\|_{L^2}\notag\\
    &\lesssim\|\omega_\kappa^qF\|_\infty
    \left(\int_0^\infty \rho^{2N}\br{\rho}^{-2Nq}\dd\rho\right)^{1/2}\notag\\
    &\lesssim\|\omega_\kappa^qF\|_\infty .
  \end{align}
  Fix $T>0$ and extend $F$ from $[0,T]$ to $\mb R$ by zero in time.
  Then, \eqref{Source-L2} deduces $F\in L^2(\mb R^{n+1})$ for this extension.
  Let $\eta_j$ be a standard mollifier on $\mb R^{n+1}$, radial in $x$ and supported in
  $B_{1/j}^{n+1}\subset\mathbb R^{n+1}$.
  We can define the smooth compactly supported radial sources as follows:
  \begin{align*}
    F_j:=\eta_j*\big(\mathbf{1}_{\{|x|<j\}}F\big)\ \ \mbox{for}\ \ j\geqslant1 .
  \end{align*}
  Because $\mathbf{1}_{\{|x|<j\}}F\to F$ in $L^2(\mb R^{n+1})$, Young's inequality and
  \cite[Section~4.4, Theorem~4.22, p.~109]{Brezis} allow $F_j\to F$ in $L^2(\mb R^{n+1})$.
  So, the Cauchy--Schwarz inequality on $[0,T]$ implies $F_j\to F$ in $L^1([0,T],L^2)$.
  For $|t-s|\leqslant1$ and $|x-y|\leqslant1$, one knows
  \begin{align*}
    \br{|x|}\leqslant2\br{|y|}
    \ \ \mbox{and}\ \ \br{t-|x|}\leqslant3\br{s-|y|}.
  \end{align*}
  Hence, recalling the support of $\eta_j$ (which implies $|t-s|\leqslant1$ and $|x-y|\leqslant1$ in the
  subsequent integrand) and using the last two inequalities, we derive
  \begin{align*}
    \omega_\kappa^q(t,|x|)|F_j(t,x)|
    &\leqslant\int_{\mb R^{n+1}}\eta_j(t-s,x-y)
    \omega_\kappa^q(t,|x|)|F(s,y)|\dd s\dd y\\
    &\lesssim\int_{\mb R^{n+1}}\eta_j(t-s,x-y)
    \omega_\kappa^q(s,|y|)|F(s,y)|\dd s\dd y\\
    &\lesssim \|\omega_\kappa^qF\|_\infty,
  \end{align*}
  which implies $\|\omega_\kappa^qF_j\|_\infty \lesssim\|\omega_\kappa^qF\|_\infty$ uniformly in $j$
  and $T$.
  Via \eqref{Local-Linear}, we claim
  \begin{align*}
    \|\Duh F_j-\Duh F\|_{\ml C([0,T],H^2)}
    \leqslant C_T\|F_j-F\|_{L^1([0,T],L^2)}\to0 .
  \end{align*}
  This implies convergence in space-time $L^2$ and, along a subsequence, on $(0,T)\times\mb R^n$.
  The estimate for smooth sources gives
  \begin{align*}
    \omega_\kappa|\Duh F|
    =\lim_{k\to\infty}\omega_\kappa|\Duh F_{j_k}|
    \lesssim\|\omega_\kappa^qF\|_\infty
    \ \ \mbox{on}\ \ (0,T)\times\mb R^n .
  \end{align*}
  Since the previous bound is uniform in $T$, taking the essential supremum over $(0,T)\times\mb R^n$ and
  letting $T\to\infty$ completes \eqref{Weighted-Duhamel}.
\end{proof}

\subsection{The fixed-point argument}\label{Sec-Global-Proof}

\begin{proof}[Proof of Theorem~\ref{Thm-Global}]
  Let us define the homogeneous solution via
  \begin{align*}
    u_{\lin}(t,x):=K_0(t)u_0(x)+K_1(t)u_1(x).
  \end{align*}
  In order to reduce to a problem with vanishing initial data, we are going to construct a compactly
  supported function with the same initial data as $u_{\lin}$.
  Let us take $\Theta\in\ml C_0^\infty([0,\infty))$ valued in $[0,1]$ fulfilling $\Theta(t)=1$ for
  $0\leqslant t\leqslant1$, and $\Theta(t)=0$ for $t\geqslant2$.
  Then, one may construct
  \begin{align*}
    E(t,x):=\Theta(t)\big(u_0(x)+tu_1(x)\big)
    \ \ \mbox{so that}\ \ (E,E_t)|_{t=0}=(u_0,u_1).
  \end{align*}
  The function $E=E(t,x)$ solves
  \begin{align*}
    E_{tt}-\Delta E-\Delta E_t
    =\underbrace{\big(\Theta''-(\Theta+\Theta')\Delta\big)u_0
    +\big((t\Theta)''-(t\Theta+(t\Theta)')\Delta\big)u_1}_{=:F_E}
  \end{align*}
  so that according to the Duhamel formula
  \begin{align*}
    u_{\lin}(t,x)=E(t,x)-\Duh F_E(t,x).
  \end{align*}
  Both $E$ and $F_E$ are radial in $x$ and supported in $[0,2]\times B_{R_{\mathrm{in}}}$, in which
  $\omega_\kappa$ is bounded.
  Estimating $E$ there and applying \eqref{Weighted-Duhamel} to $F_E$, we directly obtain
  \begin{align}
    \|\omega_\kappa u_{\lin}\|_\infty
    &\leqslant\|\omega_\kappa E\|_\infty
    +C\|\omega_\kappa^qF_E\|_\infty\notag\\
    &\leqslant C_{n,q,\kappa,R_{\mathrm{in}}}
    \|(u_0,u_1)\|_{W^{2,\infty}\times W^{2,\infty}} .
    \label{Weighted-Linear-Data}
  \end{align}
  \begin{remark}\label{Rem-Data-Regularity}
    The same regularity assumption on $u_0$ and $u_1$ in Theorem~\ref{Thm-Global} is due to the choice of
    $E$ in the derivation of \eqref{Weighted-Linear-Data}.
    To be specific, since now $F_E=-\Delta u_0-(1+t)\Delta u_1$ for $0\leqslant t\leqslant1$, both
    $\Delta u_0$ and $\Delta u_1$ come into the estimate for $\|\omega_\kappa^qF_E\|_\infty$.
    To relax the regularity assumption on $u_1$, one may take
    \begin{align*}
      E_{\mathrm h}(t,x):=\mathrm e^{-t}
      \left(u_0(x)+\int_0^t\mathrm e^{s\Delta}\bigl(u_0(x)+u_1(x)\bigr)\dd s\right)
    \end{align*}
    with the same initial data as $u_{\lin}$.
    Because of $(\partial_t+1)E_{\mathrm h}=\mathrm e^{-t}\,\mathrm e^{t\Delta}(u_0+u_1)$, we
    directly compute
    \begin{align*}
      F_{\mathrm h}:=(E_{\mathrm h})_{tt}-\Delta E_{\mathrm h}
      -\Delta(E_{\mathrm h})_t
      =E_{\mathrm h}-2\mathrm e^{-t}\,\mathrm e^{t\Delta}(u_0+u_1).
    \end{align*}
    Taking into account the compact support of the initial data, the Gaussian decay of the heat kernel
    together with the factor $\mathrm e^{-t}$ yields
    \begin{align*}
      \|\omega_\kappa E_{\mathrm h}\|_\infty
      +\|\omega_\kappa^q F_{\mathrm h}\|_\infty
      \leqslant C_{n,q,\kappa,R_{\mathrm{in}}}
      \|(u_0,u_1)\|_{L^\infty\times L^\infty}.
    \end{align*}
    Consequently, Theorem~\ref{Thm-Global} remains valid for initial data in
    $(H^2\cap L^\infty)\times L^\infty$ with the norm $\|(u_0,u_1)\|_{L^\infty\times L^\infty}$ in
    \eqref{Data-Small} as well as \eqref{Global-Decay}.
    The optimal regularity of the initial data in this weighted $L^\infty$ framework is beyond the scope
    of the present paper.
  \end{remark}

  For the fixed-point argument, we introduce the following Banach space:
  \begin{align*}
    X&:=\big\{u\in L^\infty((0,\infty)\times\mb R^n):
    u(t,\cdot)\ \ \mbox{is radial and}\ \ \|\omega_\kappa u\|_\infty<\infty\big\}
  \end{align*}
  carrying the corresponding norm $\|u\|_X:=\|\omega_\kappa u\|_\infty $.
  For any $u\in X$, we set
  \begin{align*}
    \ml T u:=u_{\lin}+\Duh(|u|^p),
  \end{align*}
  where $\ml T$ preserves radial symmetry.
  Remark that $\omega_\kappa^q|u|^p=\omega_\kappa^{q-p}|\omega_\kappa u|^p$.
  Concerning $u,v\in X$, the pointwise difference satisfies
  \begin{align*}
    \omega_\kappa^q\big||u|^p-|v|^p\big|
    \lesssim\omega_\kappa^{q-p}\big(|\omega_\kappa u|^{p-1}+|\omega_\kappa v|^{p-1}\big)
    |\omega_\kappa(u-v)|.
  \end{align*}
  Recall that $q\leqslant p$ and $\omega_\kappa\geqslant1$ leading to $\omega_\kappa^{q-p}\leqslant 1$.
  Employing \eqref{Weighted-Duhamel}, one derives
  \begin{align*}
    \|\ml T u-u_{\lin}\|_X
    &=\|\Duh(|u|^p)\|_X\leqslant C\|u\|_X^p,\\
    \|\ml T u-\ml T v\|_X
    &=\|\Duh(|u|^p-|v|^p)\|_X
    \leqslant C\big(\|u\|_X^{p-1}+\|v\|_X^{p-1}\big)\|u-v\|_X ,
  \end{align*}
  where $C$ depends on $n,p,q,\kappa$ only.
  By \eqref{Weighted-Linear-Data} and \eqref{Data-Small}, we may choose $c_*$ sufficiently small that
  \begin{align*}
    \|u_{\lin}\|_X\leqslant C_{n,q,\kappa,R_{\mathrm{in}}}c_*
    \ \ \Rightarrow\ \ 2C\big(2\|u_{\lin}\|_X\big)^{p-1}
    \leqslant\frac{1}{2}.
  \end{align*}
  Then, for $u,v\in\mathfrak B:=\{u\in X:\|u\|_X\leqslant2\|u_{\lin}\|_X\}$, it follows that
  \begin{align*}
    \|\ml T u\|_X
    &\leqslant\|u_{\lin}\|_X+C(2\|u_{\lin}\|_X)^p
    \leqslant2\|u_{\lin}\|_X,\\
    \|\ml T u-\ml T v\|_X
    &\leqslant 2C(2\|u_{\lin}\|_X)^{p-1}\|u-v\|_X
    \leqslant\frac{1}{2}\|u-v\|_X .
  \end{align*}
  The well-known contraction mapping argument yields immediately a unique fixed point $u\in\mathfrak B$,
  in which its bound $\|u\|_X\leqslant2\|u_{\lin}\|_X$ and \eqref{Weighted-Linear-Data}
  deduce \eqref{Global-Decay}.

  We are going to justify the required regularity in \eqref{Solution-Class}, which holds obviously for
  $u_{\lin}$ thanks to the compactly supported data belonging to $H^2\times L^2$.
  For the remaining $L^p$ integrability on $u$, we may apply \eqref{Source-L2} to $|u|^p$ and obtain
  \begin{align*}
    \int_0^T\|u(s,\cdot)\|_{L^{2p}}^p\dd s
    &=\int_0^T\big\||u(s,\cdot)|^p\big\|_{L^2}\dd s
    \lesssim T\|\omega_\kappa^q|u|^p\|_\infty
    \leqslant T\|u\|_X^p .
  \end{align*}
  That is to say, $|u|^p\in L^1([0,T],L^2)$, so \eqref{Local-Linear} derives
  \begin{align*}
    \Duh(|u|^p)\in\ml C([0,T],H^2)\cap\ml C^1([0,T],L^2).
  \end{align*}
  Thus, taking $u_{\lin}+\Duh(|u|^p)$ as the representative of $u$, we obtain \eqref{Solution-Class}
  and \eqref{Mild-Equation}.

  We extend uniqueness from $\mathfrak B$ to the class of mild solutions in
  $L^\infty((0,T)\times\mb R^n)$ for each $T>0$ (without such a bound for $\|u\|_X$).
  First of all, the solution $u$ belongs to this class since $\omega_\kappa\geqslant1$.
  Let $v$ be any mild solution in the same class with the same data.
  By Remark~\ref{Rem-Uniqueness}, for $s\in(0,T)$, one can get
  \begin{align*}
    \big\||u(s,\cdot)|^p-|v(s,\cdot)|^p\big\|_{L^2}
    \leqslant C_T\|u(s,\cdot)-v(s,\cdot)\|_{L^2},
  \end{align*}
  where $C_T$ depends only on $p$ and the $L^\infty((0,T)\times\mb R^n)$ norms of $u,v$.
  By \eqref{Mild-Equation} and the bound \mbox{$|k_1(t-s,\xi)|\leqslant t-s\leqslant T$}, we therefore
  arrive at
  \begin{align*}
    \|u(t,\cdot)-v(t,\cdot)\|_{L^2}
    &\leqslant\int_0^t(t-s)
    \big\||u(s,\cdot)|^p-|v(s,\cdot)|^p\big\|_{L^2}\dd s\\
    &\leqslant TC_T\int_0^t\|u(s,\cdot)-v(s,\cdot)\|_{L^2}\dd s .
  \end{align*}
  Gronwall's inequality yields $\|u(t,\cdot)-v(t,\cdot)\|_{L^2}=0$ for every $t\in[0,T]$, which gives the
  asserted uniqueness.
\end{proof}

\section{Finite-time blow-up for \texorpdfstring{$p<\pStr(n)$}{p < pStr(n)}}\label{Sec-Blowup}

It remains actually to prove blow-up for
\begin{align}\label{New-Subcritical}
  \frac{n+1}{n-1}<p<\pStr(n)\ \ \mbox{when}\ \ n\geqslant 4
\end{align}
because, under the hypotheses of Theorem~\ref{Thm-Blowup}, \cite[Theorem~2.2 with $\beta=0$]{Fino-Hamza}
already excludes global in-time mild solutions for $1<p\leqslant\frac{n+1}{n-1}$.

\subsection{An upper bound for the nonlinear source}\label{Sec-Mass}

Local in-time existence and uniqueness for $1<p<\pStr(n)$ can follow from
\cite[Chapter~6, Section~1, Theorem~1.4, pp.~185--186]{Pazy}.
We next verify its two hypotheses on $H^2\times L^2$.
\begin{itemize}
  \item \textbf{The linear semigroup.}
    For $(f,g)\in H^2\times L^2$, set
    \begin{align*}
      S(t)(f,g):=\big(K_0(t)f+K_1(t)g,\partial_t K_0(t)f+\partial_t K_1(t)g\big).
    \end{align*}
    The initial conditions and uniqueness for the corresponding homogeneous ODE at each frequency yield
    $S(0)=I$ and
    \begin{align*}
      S(t+s)=S(t)S(s)
      \ \ \mbox{for}\ \ t,s\geqslant0,
    \end{align*}
    respectively.
    The multiplier bounds in Subsection~\ref{Sec-Linear} and the dominated convergence theorem put
    forward strong continuity, so that $(S(t))_{t\geqslant0}$ is a $C_0$-semigroup on $H^2\times L^2$.
  \item \textbf{The nonlinear forcing.}
    The semilinear state equation associated with $S(t)$ has the forcing $(f,g)\mapsto(0,|f|^p)$.
    The Sobolev embedding $H^2\hookrightarrow L^{2p}$ holds since $1<p<\pStr(n)<\frac{n}{n-4}$ (denotes
    $+\infty$ as $n=4$) for any $n\geqslant 4$.
    Concerning $f_1,f_2\in H^2$, H\"older's inequality gives
    \begin{align*}
      \big\||f_1|^p-|f_2|^p\big\|_{L^2}
      &\lesssim\big(\|f_1\|_{L^{2p}}^{p-1}+\|f_2\|_{L^{2p}}^{p-1}\big)\|f_1-f_2\|_{L^{2p}}\\
      &\lesssim\big(\|f_1\|_{H^2}^{p-1}+\|f_2\|_{H^2}^{p-1}\big)\|f_1-f_2\|_{H^2}.
    \end{align*}
    That is to say, the forcing is locally Lipschitz on $H^2\times L^2$.
\end{itemize}
Consequently, applying \cite[Theorem~1.4]{Pazy}, we obtain a unique maximal mild solution to the
semilinear state equation together with the continuation criterion stated in
Remark~\ref{Rem-Continuation}.
Taking the first component of the corresponding integral equation yields precisely \eqref{Mild-Equation}.

Suppose, to the contrary, that the last maximal mild solution $u$ exists globally in time.
Writing $P_f:=\int_{\mb R^n}f(x)\dd x$ for $f\in L^1$, we record \eqref{Positive-Mean} and the source
integral at radius $R>0$ by
\begin{align*}
  P_{u_1}>0
  \ \ \mbox{and}\ \ I_R:=\int_0^R\int_{B_R}|u(t,x)|^p\dd x\dd t .
\end{align*}
Thanks to \eqref{Mild-Equation}, $u$ satisfies \eqref{Main-Problem} in distributions.
Integration by parts shows
\begin{align}
  &\int_0^\infty\int_{\mb R^n}u(\Phi_{tt}-\Delta\Phi+\Delta\Phi_t)\dd x\dd t\notag\\
  &\qquad=\int_0^\infty\int_{\mb R^n}|u|^p\Phi\dd x\dd t
  +\int_{\mb R^n}\big[u_1\Phi|_{t=0}-u_0\big(\Phi_t|_{t=0}+\Delta\Phi|_{t=0}\big)\big]\dd x
  \label{Weak-Identity}
\end{align}
for any $\Phi\in\ml C_0^\infty([0,\infty)\times\mb R^n)$.
Let us choose the cylinder cutoff $\Phi$ used in
\cite[proof of Theorem~2.2 with $d=1$ and $T=2R$]{Fino-Hamza}, taking the same integer power
$k\geqslant2p'$ in time and space.
To be specific, we set
\begin{align*}
  \begin{cases}
    \mathbf1_{[0,R]\times B_R}\leqslant\Phi\leqslant\mathbf1_{[0,2R]\times B_{2R}},\\[2pt]
    |\Phi_{tt}|+|\Delta\Phi|\lesssim R^{-2}\Phi^{\frac{1}{p}},\\[2pt]
    |\Delta\Phi_t|\lesssim R^{-3}\Phi^{\frac{1}{p}} .
  \end{cases}
\end{align*}
\begin{remark}
  Recalling the cutoff function $\Theta$ introduced in Subsection~\ref{Sec-Global-Proof}, an example of
  the above cylinder cutoff is given by
  \begin{align*}
    \Phi(t,x):=\left[\Theta\left(\frac{t}{R}\right)
    \Theta\left(\frac{|x|}{R}\right)\right]^k
  \end{align*}
  with $k\in\mb N$ such that $k\geqslant2p'$.
\end{remark}
Furthermore, take $R$ so large that $\supp u_0\cup\supp u_1\subset B_R$.
Then, $\Phi|_{t=0}=1$ and $\Phi_t|_{t=0}=0=\Delta\Phi|_{t=0}$ on $B_R$.
Setting a new functional
\begin{align*}
  J_R:=\int_0^{2R}\int_{B_{2R}}|u|^p\Phi\dd x\dd t\geqslant I_R ,
\end{align*}
we apply \eqref{Weak-Identity} and then Young's inequality to have
\begin{align*}
  P_{u_1}+J_R
  &=\int_0^{2R}\int_{B_{2R}}u(\Phi_{tt}-\Delta\Phi+\Delta\Phi_t)\dd x\dd t\\
  &\leqslant C\int_0^{2R}\int_{B_{2R}}|u|\Phi^{\frac{1}{p}}R^{-2}\dd x\dd t
  +C\int_0^{2R}\int_{B_{2R}}|u|\Phi^{\frac{1}{p}}R^{-3}\dd x\dd t\\
  &\leqslant\frac{1}{2}J_R
  +C\int_0^{2R}\int_{B_{2R}}R^{-2p'}\dd x\dd t
  +C\int_0^{2R}\int_{B_{2R}}R^{-3p'}\dd x\dd t\\
  &=\frac{1}{2}J_R+2CR|B_{2R}|\big(R^{-2p'}+R^{-3p'}\big).
\end{align*}
Absorbing $\frac{1}{2}J_R$ yields
\begin{align}\label{Cylinder-Upper}
  P_{u_1}+I_R\lesssim R^{n+1-2p'}\ \ \mbox{for}\ \ R\gg1 .
\end{align}
Unfortunately, in the target range \eqref{New-Subcritical}, the exponent
$n+1-2p'=\frac{(n-1)p-(n+1)}{p-1}$ is positive, so \eqref{Cylinder-Upper} allows polynomial growth
of $I_R$.
Since this upper bound alone does not rule out global in-time existence, we are led to seek an iterative
lower bound for the nonlinear source integral over a larger cylinder.

\subsection{A lower bound for the nonlinear source}\label{Sec-Earlier}

At radius $3R$, \eqref{Cylinder-Upper} gives $I_{3R}\lesssim R^{n+1-2p'}$ for $R\gg1$.
The iteration in Subsection~\ref{Sec-Iteration} needs the following lower bound:
\begin{align*}
  I_{3R}\gtrsim R^{\frac{\gamma(p,n)}{2p}}\bigl(P_{u_1}+I_\ell\bigr)^p
\end{align*}
at the same radius $3R$, where $\ell:=R^{\frac{1}{p}}$ and $I_\ell$ is the source integral on
$[0,\ell]\times B_\ell$.
For $\ell+t\leqslant3R$ when $R\gg1$ as well as $R\leqslant t\leqslant2R$, one deduces that
\begin{align*}
  \int_R^{2R}\int_{B_{\ell+t}}|u|^p\dd x\dd t
  \leqslant\int_0^{3R}\int_{B_{3R}}|u|^p\dd x\dd t=I_{3R}.
\end{align*}
We use \eqref{Weak-Identity} again with another test function $\Phi$.
Motivated by the positive solutions used to test the wave equation in
\cite{Yordanov-Zhang,Zhou,Zhou-Han}, we choose a positive weight $\Psi$ satisfying
\begin{align*}
  \Psi_{tt}-\Delta\Psi+\Delta\Psi_t=0
\end{align*}
and cut it off in time and space to obtain $\Phi$.
For a suitable choice of $\Psi=\Psi(t,x)$, we shall derive the lower bound estimate
\begin{align*}
  \int_{\mb R^n}u(t,x)\Psi(t,x)\dd x
  \gtrsim\ell\big(P_{u_1}+I_\ell\big)
  \ \ \mbox{for}\ \ R\leqslant t\leqslant2R.
\end{align*}
To restrict the spatial integration to $B_{\ell+t}$ for $R\leqslant t\leqslant2R$, we consider radial
symmetry through the following exterior estimate.
Its proof uses $p<2$ in the form
\begin{align}\label{Two-Scales}
  \frac{\ell}{\sqrt R}=R^{\frac{1}{p}-\frac{1}{2}}\to\infty
  \ \ \mbox{as}\ \ R\to\infty .
\end{align}

\begin{lemma}[Weighted exterior estimate]\label{Lem-Exterior}
  Assume \eqref{New-Subcritical} and suppose that the maximal mild solution for the data in
  Theorem~\ref{Thm-Blowup} exists globally in time.
  Let $\ell=R^{\frac{1}{p}}$.
  For every $\vartheta>0$, it holds that
  \begin{align}\label{Exterior-Bound}
    \int_0^{2R}\int_{|x|>\ell+t}\mathrm e^{\frac{|x|-t}{\ell}}
    \big(|u(t,x)|+|u(t,x)|^p\big)\dd x\dd t\leqslant C_\vartheta R^{-\vartheta}
  \end{align}
  as $R\gg1$.
\end{lemma}

We prove Lemma~\ref{Lem-Exterior} in Appendix~\ref{App-Exterior}.
For the classical wave equation (see \cite[Section~2]{Yordanov-Zhang}), the exterior contribution
vanishes due to finite propagation as in \eqref{Crucial-01}.
Although this property is no longer available for \eqref{Main-Problem}, if
$0<\Psi(t,x)\leqslant\mathrm e^{\frac{|x|-t}{\ell}}$, then it is bounded by $\mathrm e$ on $B_{\ell+t}$
and
\begin{align*}
  \int_R^{2R}\int_{\mb R^n}u\Psi\dd x\dd t
  =\int_R^{2R}\int_{B_{\ell+t}}u\Psi\dd x\dd t
  +\underbrace{\int_R^{2R}\int_{\mb R^n\backslash B_{\ell+t}}
  u\Psi\dd x\dd t}_{O(R^{-1})\ \text{by Lemma~\ref{Lem-Exterior} with }\vartheta=1}.
\end{align*}
Thus, we may still restrict the spatial integration to $B_{\ell+t}$ up to a negligible error in deriving
the iterative lower bound for $I_{3R}$.

\begin{prop}[Iterative lower bound for $I_{3R}$]\label{Prop-Iteration}
  Assume \eqref{New-Subcritical} and suppose that the maximal mild solution for the data in
  Theorem~\ref{Thm-Blowup} exists globally in time.
  There exist $c>0$ and $R_0\geqslant1$ such that
  \begin{align}\label{Mass-Iteration}
    I_{3R}\geqslant cR^{\frac{\gamma(p,n)}{2p}}\big(P_{u_1}+I_{R^{1/p}}\big)^p
    \ \ \mbox{for}\ \ R\geqslant R_0 .
  \end{align}
\end{prop}

\begin{proof}
  Following \cite[Section~2]{Yordanov-Zhang}, we consider the spherical average on
  $\mb S^{n-1}:=\partial B_1$ as follows:
  \begin{align*}
    \phi(x):=\frac{1}{|\mb S^{n-1}|}\int_{\mb S^{n-1}}\mathrm e^{x\cdot\omega}\dd\omega ,
  \end{align*}
  which satisfies $\phi(0)=1$ and $\Delta\phi=\phi$.
  Let us denote
  \begin{align*}
    \alpha_b:=b\sqrt{1+\frac{b^2}{4}}+\frac{b^2}{2}
    \ \ \mbox{for}\ \ 0<b\leqslant1 .
  \end{align*}
  We fix a sufficiently large $R$, take $\ell=R^{\frac{1}{p}}$ as well as
  $b=\frac{1}{\ell}=R^{-\frac{1}{p}}$, and introduce the $R$-dependent separated weight
  \begin{align*}
    \Psi_b(t,x):=\mathrm e^{-\alpha_b t}\phi(bx).
  \end{align*}
  Carrying the adjoint operator $L^*:=\partial_t^2-\Delta+\Delta\partial_t$, we have
  \begin{align*}
    L^*\Psi_b=\big(\alpha_b^2-(1+\alpha_b)b^2\big)\Psi_b=0 .
  \end{align*}
  Recalling $\psi(z)=\frac{z}{\sqrt{1+z}}$ for $z>0$ from the paragraph following
  \eqref{Average-Density}, we observe
  \begin{align}\label{Adjoint-Rate}
    \psi(\alpha_b)=\frac{\alpha_b}{\sqrt{1+\alpha_b}}=b
    \ \ \mbox{and}\ \ 0\leqslant\alpha_b-b\lesssim b^2
    \ \ \mbox{for}\ \ 0<b\leqslant1 .
  \end{align}

  For this fixed $R>0$, we introduce the following two weighted spatial moments:
  \begin{align*}
    U_b(t):=\int_{\mb R^n}u(t,x)\Psi_b(t,x)\dd x
    \ \ \mbox{and}\ \ Q_b(t):=\int_{\mb R^n}|u(t,x)|^p\Psi_b(t,x)\dd x .
  \end{align*}
  To verify their integrability in time, observe that the spherical average gives
  $0<\phi(bx)\leqslant\mathrm e^{b|x|}$ from $x\cdot\omega\leqslant|x|$.
  The inequality $\alpha_b\geqslant b=\frac{1}{\ell}$ according to \eqref{Adjoint-Rate} leads to
  \begin{align*}
    0<\Psi_b(t,x)
    \leqslant\mathrm e^{b|x|-\alpha_b t}\leqslant\mathrm e^{b(|x|-t)}
    =\mathrm e^{\frac{|x|-t}{\ell}} .
  \end{align*}
  \begin{itemize}
    \item
      For $|x|\leqslant\ell+t$, we have $\Psi_b(t,x)\leqslant\mathrm e$.
      By \eqref{Solution-Class},
      \begin{align*}
      	u\in\ml C([0,2R],L^2)\cap L^p((0,2R),L^{2p}),
      \end{align*} so both $u$ and
      $|u|^p$ belong to $L^1((0,2R),L^2)$.
      H\"older's inequality on $B_{\ell+2R}$ implies
      \begin{align*}
        \int_0^{2R}\int_{|x|\leqslant\ell+t}(|u|+|u|^p)\Psi_b\dd x\dd t
        \leqslant\mathrm e\int_0^{2R}\int_{B_{\ell+2R}}(|u|+|u|^p)\dd x\dd t<\infty .
      \end{align*}
    \item
      For $|x|>\ell+t$, Lemma~\ref{Lem-Exterior} with $\vartheta=1$ immediately gives
      \begin{align*}
        \int_0^{2R}\int_{|x|>\ell+t}(|u|+|u|^p)\Psi_b\dd x\dd t
        \leqslant\int_0^{2R}\int_{|x|>\ell+t}\mathrm e^{\frac{|x|-t}{\ell}}(|u|+|u|^p)\dd x\dd t\lesssim R^{-1}.
      \end{align*}
  \end{itemize}
  All in all, $U_b(t)$ and $Q_b(t)$ are well defined for $t\in(0,2R)$ and belong to $L^1(0,2R)$.

  Next, to derive a weak identity relating $U_b$ and $Q_b$, we justify the choice $\Phi=\varpi\Psi_b$ in
  \eqref{Weak-Identity} for $\varpi\in\ml C_0^\infty([0,2R))$.
  Set the next auxiliary function:
  \begin{align*}
    \Phi_H(t,x):=\varpi(t)\Psi_b(t,x)\chi_H(x)
    \ \ \mbox{with}\ \ \chi_H(x):=\Theta\left(\frac{|x|}{H}\right) \ \ \mbox{for}\ \ H>0,
  \end{align*}
  where $\Theta$ is the cutoff function introduced in Subsection~\ref{Sec-Global-Proof}.
  Since $\partial_t\Psi_b=-\alpha_b\Psi_b$ and $|\nabla\Psi_b|\leqslant b\Psi_b$, the cutoff error in
  \eqref{Weak-Identity} satisfies
  \begin{align*}
    &\left|\int_0^\infty\int_{\mb R^n}
    u\big(L^*\Phi_H-\chi_H L^*(\varpi\Psi_b)\big)\dd x\dd t\right|\\
    &\qquad=\left|\int_0^{2R}\int_{\mb R^n}
    u\big(\varpi'-(1+\alpha_b)\varpi\big)
    \big(2\nabla\Psi_b\cdot\nabla\chi_H+\Psi_b\Delta\chi_H\big)\dd x\dd t\right|\\
    &\qquad\leqslant C_{\varpi,R}\left(\frac{1}{H}+\frac{1}{H^2}\right)
    \underbrace{\int_0^{2R}\int_{H<|x|<2H}|u|\Psi_b\dd x\dd t}_{
    \leqslant\|u\Psi_b\|_{L^1((0,2R)\times\mb R^n)}<\infty}
    \to0\ \ \mbox{as}\ \ H\to\infty .
  \end{align*}
  Substituting $\Phi_H=\varpi\Psi_b\chi_H$ into \eqref{Weak-Identity} and employing the last estimate, we
  arrive at
  \begin{align*}
    &\int_0^{2R}\int_{\mb R^n}
    \underbrace{u\chi_H L^*(\varpi\Psi_b)}_{
    \leqslant C_{\varpi,R}|u|\Psi_b\in L^1}\dd x\dd t+o(1)\\
    &\qquad=\int_0^{2R}\int_{\mb R^n}
    \underbrace{|u|^p\varpi\Psi_b\chi_H}_{
    \leqslant C_\varpi|u|^p\Psi_b\in L^1}\dd x\dd t+\underbrace{\int_{\mb R^n}
    \big[u_1\Phi_H(0)-u_0\big(\partial_t\Phi_H(0)+\Delta\Phi_H(0)\big)\big]\dd x}_{
    \chi_H\equiv1\ \text{near }\supp u_0\cup\supp u_1\ \text{for }H\gg1}
  \end{align*}
  as $H\to\infty$ for fixed $R$, where we used
  \begin{align*}
    L^*(\varpi\Psi_b)=(\varpi''-\sigma_b\varpi')\Psi_b
    \ \ \mbox{with}\ \ \sigma_b:=2\alpha_b-b^2=b\sqrt{4+b^2}.
  \end{align*}
  Hence, the dominated convergence theorem yields \eqref{Weak-Identity} with $\Phi=\varpi\Psi_b$.
  Namely,
  \begin{align*}
    \int_0^{2R}\big(\varpi''(t)-\sigma_b\varpi'(t)\big)U_b(t)\dd t
    =\int_0^{2R}\varpi(t)Q_b(t)\dd t-\varpi'(0)U_{b,0}+\varpi(0)U_{b,\sigma}
  \end{align*}
  for every $\varpi\in\ml C_0^\infty([0,2R))$, where
  \begin{align*}
    U_{b,0}:=\int_{\mb R^n}u_0(x)\phi(bx)\dd x
    \ \ \mbox{and}\ \ U_{b,\sigma}:=\int_{\mb R^n}\big(u_1(x)+(\alpha_b-b^2)u_0(x)\big)\phi(bx)\dd x .
  \end{align*}
  Note that $U_b(0)=U_{b,0}$ and $(U_b'+\sigma_b U_b)(0)=U_{b,\sigma}$.
  Taking $\varpi\in\ml C_0^\infty(0,2R)$, we obtain by the definition of distributional derivatives that
  \begin{align}
    &\big\langle(U_b'+\sigma_bU_b)',\varpi\big\rangle
    =\int_0^{2R}\big(\varpi''(t)-\sigma_b\varpi'(t)\big)U_b(t)\dd t=\langle Q_b,\varpi\rangle\notag\\
    &\qquad\Rightarrow\ \ (U_b'+\sigma_bU_b)'=Q_b\notag\\
    &\qquad\Rightarrow\ \ U_b'(t)+\sigma_bU_b(t)
    =U_{b,\sigma}+\int_0^t Q_b(s)\dd s\notag\\
    &\qquad\Rightarrow\ \ U_b(t)=\mathrm e^{-\sigma_b t}U_{b,0}
    +\frac{1-\mathrm e^{-\sigma_b t}}{\sigma_b}\,U_{b,\sigma}
    +\int_0^t\frac{1-\mathrm e^{-\sigma_b(t-s)}}{\sigma_b}\,Q_b(s)\dd s
    \label{Weighted-Mass-ODE}
  \end{align}
  for almost every $t\in[0,2R]$.

  As $R\to\infty$, we have $b\to0$, $\alpha_b-b^2\to0$ and $\phi(bx)\to1$ uniformly on the compact
  support of the data.
  Hence,
  \begin{align}\label{Weighted-Initial-Limits}
    U_{b,\sigma}\to P_{u_1}>0
    \ \ \mbox{and}\ \ U_{b,0}\to P_{u_0}
    \ \ \mbox{as}\ \ R\to\infty .
  \end{align}
  Via Jensen's inequality and the vanishing average of $\omega$ over the sphere $\mb S^{n-1}$, one gets
  \begin{align*}
    \phi(by)\geqslant\exp\left(\frac{1}{|\mb S^{n-1}|}
    \int_{\mb S^{n-1}}by\cdot\omega\dd\omega\right)=1 .
  \end{align*}
  Recalling $\alpha_b\ell=\sqrt{1+\frac{b^2}{4}}+\frac{b}{2}\leqslant2$, the restriction of the spatial
  integral to $B_\ell$ addresses
  \begin{align*}
    \int_0^\ell Q_b(s)\dd s
    &\geqslant \int_0^\ell\int_{B_\ell}|u(s,y)|^p
    \underbrace{\mathrm e^{-\alpha_b s}\phi(by)}_{\geqslant\,\mathrm{e}^{-\alpha_b\ell}\geqslant\,\mathrm e^{-2}}
    \dd y\dd s
    \geqslant \mathrm e^{-2}I_\ell .
  \end{align*}
  For $R\leqslant t\leqslant2R$ and $0\leqslant s\leqslant\ell$, we claim that $\sigma_b\asymp\ell^{-1}$
  as well as $\sigma_b(t-s)\gtrsim\frac{R-\ell}{\ell}\to\infty$ uniformly in $s,t$.
  Consequently,
  \begin{align*}
    \frac{1-\mathrm e^{-\sigma_b(t-s)}}{\sigma_b}
    \geqslant\frac{1}{2\sigma_b}\gtrsim\ell
    \ \ \mbox{for}\ \ R\gg1 .
  \end{align*}
  The time kernel and $Q_b$ are nonnegative.
  Thus, we may restrict the source integral in \eqref{Weighted-Mass-ODE} to $[0,\ell]\subset [0,t]$ via
  $\ell\leqslant R\leqslant t$.
  By \eqref{Weighted-Initial-Limits}, $U_{b,\sigma}\geqslant\frac{1}{2}P_{u_1}$ for large $R$, while
  $|U_{b,0}|$ stays bounded.
  As $R\to\infty$, i.e. $\ell P_{u_1}=R^{\frac{1}{p}}P_{u_1}\to\infty$, we now estimate
  \begin{align}
    U_b(t)&\geqslant -\mathrm e^{-\sigma_b t}|U_{b,0}|
    +\frac{1-\mathrm e^{-\sigma_b t}}{\sigma_b}U_{b,\sigma}
    +\int_0^\ell\frac{1-\mathrm e^{-\sigma_b(t-s)}}{\sigma_b}Q_b(s)\dd s
    \notag\\
    &\geqslant -|U_{b,0}|+c\ell(P_{u_1}+I_\ell)\notag\\
    &\gtrsim \ell(P_{u_1}+I_\ell)
    \ \ \mbox{for}\ \ R\leqslant t\leqslant2R .
    \label{Lower-Weighted-Mass}
  \end{align}

  Applying H\"older's inequality on $\{(t,x):R\leqslant t\leqslant2R,\ |x|\leqslant\ell+t\}$ and using
  $\ell+t<3R$ for sufficiently large $R$, one obtains
  \begin{align}
    &\underbrace{R\ell(P_{u_1}+I_\ell)\lesssim
    \int_R^{2R}U_b(t)\dd t}_{\text{by \eqref{Lower-Weighted-Mass}}}
    =\int_R^{2R}\int_{B_{\ell+t}}u\Psi_b\dd x\dd t+O(R^{-1})\notag\\
    &\qquad\leqslant
    \left(\int_R^{2R}\int_{B_{\ell+t}}|u|^p\dd x\dd t\right)^{1/p}
    \left(\int_R^{2R}\int_{B_{\ell+t}}\Psi_b^{p'}\dd x\dd t\right)^{1/p'}
    +O(R^{-1})\notag\\
    &\qquad\leqslant I_{3R}^{\frac{1}{p}}
    \left(\int_R^{2R}\int_{B_{\ell+t}}\Psi_b^{p'}\dd x\dd t\right)^{1/p'}
    +O(R^{-1}).
    \label{Holder-Mass}
  \end{align}
  Let us now take $x=\ell y$ and $t=\ell\tau$ in this weight integral.
  By \cite[(2.5)]{Yordanov-Zhang} on $B_{1+\tau}$, $\alpha_b\geqslant b$ and $1+\tau\asymp\frac{R}{\ell}$
  on its interval of integration, one deduces
  \begin{align*}
    \int_R^{2R}\int_{B_{\ell+t}}\Psi_b^{p'}\dd x\dd t
    &=\ell^{n+1}\int_{R/\ell}^{2R/\ell}\mathrm e^{-p'(\alpha_b-b)\ell\tau}
    \int_{B_{1+\tau}}\big(\mathrm e^{-\tau}\phi(y)\big)^{p'}\dd y\dd\tau\\
    &\lesssim\ell^{n+1}\int_{R/\ell}^{2R/\ell}(1+\tau)^{n-1-Np'}\dd\tau\\
    &\lesssim R^{n-Np'}\ell^{1+Np'}.
  \end{align*}
  Due to $R^{-1}=o(R\ell P_{u_1})$, we can absorb the exterior error in \eqref{Holder-Mass}.
  Raising the resulting inequality to the power $p$, we obtain
  \begin{align*}
    I_{3R}\gtrsim R^{n-Np}\ell^{1-Np}(P_{u_1}+I_\ell)^p,
  \end{align*}
  which yields \eqref{Mass-Iteration} by recalling $\ell=R^{\frac{1}{p}}$ and $N=\frac{n-1}{2}$.
\end{proof}
\begin{remark}
  Let us explain the choice of $\ell=R^{\frac{1}{p}}$ in view of the iteration in
  Subsection~\ref{Sec-Iteration}.
  Assume that $I_s\gtrsim s^d$ for some $d>0$ and all sufficiently large $s$.
  To retain the power $R^d$ in the next iteration, we choose $\ell$ such that
  \begin{align*}
    I_\ell^p\gtrsim\ell^{pd}=R^d
    \ \ \Rightarrow\ \ \ell=R^{\frac{1}{p}} .
  \end{align*}
  With this choice, the last estimate in the proof of Proposition~\ref{Prop-Iteration} gives
  \begin{align*}
    I_{3R}\gtrsim
    \underbrace{R^{n-Np}\ell^{1-Np}}_{=R^{\frac{\gamma(p,n)}{2p}}}
    \underbrace{I_\ell^p}_{\gtrsim R^d}
    \gtrsim R^{d+\frac{\gamma(p,n)}{2p}} .
  \end{align*}
  Namely, in the subcritical Strauss case, each iteration increases the exponent $d$ by
  $\frac{\gamma(p,n)}{2p}>0$.
\end{remark}
\subsection{Completion of the blow-up proof}\label{Sec-Iteration}

\begin{proof}[Proof of Theorem~\ref{Thm-Blowup}]
  Suppose, to the contrary, that the maximal mild solution exists globally in time.
  In the remaining range \eqref{New-Subcritical}, both $n+1-2p'$ and $\gamma(p,n)$ are positive.
  We claim that for each integer $j\geqslant1$ there exist $\widetilde{C}_j>0$ and $R_j\geqslant1$
  such that
  \begin{align*}
    I_R\geqslant\widetilde{C}_j R^{\frac{j\gamma(p,n)}{2p}}
    \ \ \mbox{for}\ \ R\geqslant R_j .
  \end{align*}
  \begin{itemize}
    \item
      For $j=1$, the claim follows from \eqref{Mass-Iteration} and $P_{u_1}>0$ since
      \begin{align*}
        I_R\geqslant c\Big(\frac{R}{3}\Big)^{\frac{\gamma(p,n)}{2p}}P_{u_1}^p
        \ \ \mbox{for}\ \ R\geqslant3R_0 .
      \end{align*}
      In other words, $\widetilde{C}_1:=c3^{-\frac{\gamma(p,n)}{2p}}P_{u_1}^p$ and $R_1:=3R_0$.
    \item
      Assume that the claim holds for some $j\geqslant1$.
      Then, for $R\geqslant\max\{R_0,R_j^p\}$, plugging the induction hypothesis to $I_{R^{1/p}}$ in
      \eqref{Mass-Iteration}, we obtain
      \begin{align*}
        I_{3R}\geqslant cR^{\frac{\gamma(p,n)}{2p}}
        \Big(\widetilde{C}_j\big(R^{\frac{1}{p}}\big)^{\frac{j\gamma(p,n)}{2p}}\Big)^p
        =c\,\widetilde{C}_j^p R^{\frac{(j+1)\gamma(p,n)}{2p}} .
      \end{align*}
      Replacing $R$ by $\frac{R}{3}$ yields this claim for $j+1$ with
      \begin{align*}
        \widetilde{C}_{j+1}:=c\,\widetilde{C}_j^p3^{-\frac{(j+1)\gamma(p,n)}{2p}}
        \ \ \mbox{and}\ \ R_{j+1}:=3\max\{R_0,R_j^p\}.
      \end{align*}
  \end{itemize}

  Finally, we fix a sufficiently large integer $j$ such that $\frac{j\gamma(p,n)}{2p}>n+1-2p'$.
  Combining the derived lower bound with \eqref{Cylinder-Upper}, we deduce
  \begin{align*}
    0<\widetilde{C}_j
    \leqslant R^{-\frac{j\gamma(p,n)}{2p}}I_R
    \lesssim R^{n+1-2p'-\frac{j\gamma(p,n)}{2p}}\to0
    \ \ \mbox{as}\ \ R\to\infty ,
  \end{align*}
  which is a contradiction.
  Thus, $T_{\max}<\infty$.
\end{proof}

\section{Final remarks}\label{Sec-Final}
\subsection{Conjecture in higher dimensions}
In view of Theorems~\ref{Thm-Global} and~\ref{Thm-Blowup}, it is natural to ask whether $\pStr(n)$
remains the critical exponent for \eqref{Main-Problem} without the radial assumption for $n\geqslant4$.
Furthermore, even in the radial framework, it remains open whether sufficiently small data yield global
in-time existence for the critical case $p=\pStr(n)$.

\medskip
\noindent\textbf{Conjecture.}
Let $n\geqslant4$ and consider the Cauchy problem \eqref{Main-Problem} with initial data
$u_0,u_1\in\ml C_0^\infty$ being not necessarily radial.
\begin{enumerate}[label=\textup{(\alph*)}]
  \item
    The critical exponent is $p_{\mathrm{crit}}(n)=\pStr(n)$.
  \item
    At $p=\pStr(n)$, sufficiently small initial data yield a global in-time solution.
\end{enumerate}

\subsection{An example of global in-time existence for \texorpdfstring{$p=p_{\mathrm{crit}}(4)$}{p = pcrit(4)}}
\label{Sec-Critical-Example}
Let us give an example in support of conjecture~\textup{(b)} when $n=4$, in which scenario
$p_{\mathrm{crit}}(4)=\pStr(4)=2$.
We fix the special radial data
\begin{align}\label{Choice-g}
  (u_0,u_1)=(0,\varepsilon g)\ \ \mbox{where}\ \ g(x):=
  \begin{cases}
    \exp\!\big(-\frac{1}{1-|x|^2}\big)&\mbox{if}\ \ |x|<1,\\
    0&\mbox{if}\ \ |x|\geqslant1 .
  \end{cases}
\end{align}
Thanks to $g\in\ml C_0^\infty(\mb R^4)$ and $\int_{\mb R^4}g(x)\dd x>0$, Theorem~\ref{Thm-Blowup} states
finite-time blow-up for every $1<p<p_{\mathrm{crit}}(4)$ and every $\varepsilon>0$.
At the critical exponent $p=p_{\mathrm{crit}}(4)=2$, however, we claim that the same initial data yield a
global in-time mild solution for all sufficiently small $\varepsilon>0$.

In order to apply Lemma~\ref{Lem-Endpoint-Linear} in Appendix~\ref{App-Endpoint} to the nonlinear term
$|u|^2$, we introduce the next weighted space-time norm:
\begin{align}\label{Endpoint-Norm}
  \|v\|_{X_4}^2:=\int_0^\infty\int_{\mb R^4}w(|x|)|v(t,x)|^2\dd x\dd t
  \ \ \mbox{with}\ \ w(r):=r^{-2}+r^{-\frac{1}{2}} .
\end{align}
To guarantee $|u|^2\in L^1((0,\infty),L^2(\mb R^4))$ as well, we take the Banach space $Y_4$ of radial
functions in $X_4\cap L^2((0,\infty),\dot H^1(\mb{R}^4))$ endowed with the norm
\begin{align*}
  \|v\|_{Y_4}:=\|v\|_{X_4}+\|\nabla v\|_{L^2_{t,x}}.
\end{align*}
Actually, for $u,v\in Y_4$, employing the Sobolev embedding $\dot H^1\hookrightarrow L^4$ in $\mb R^4$,
one has
\begin{align*}
  \int_0^\infty\|u(s,\cdot)v(s,\cdot)\|_{L^2}\dd s
  &\leqslant\int_0^\infty\|u(s,\cdot)\|_{L^4}\|v(s,\cdot)\|_{L^4}\dd s
  \lesssim\|\nabla u\|_{L^2_{t,x}}\|\nabla v\|_{L^2_{t,x}} .
\end{align*}
Moreover, by the Cauchy--Schwarz inequality, it holds that
\begin{align*}
  \int_0^\infty\int_{\mb R^4}w(|x|)|u(s,x)v(s,x)|\dd x\dd s
  \leqslant\|u\|_{X_4}\|v\|_{X_4}.
\end{align*}
Thus, for $s>0$, the product
\begin{align*}
  u(s,\cdot)v(s,\cdot)\in L^2(\mb R^4)\cap L^1(\mb R^4,w(|x|)\dd x)
\end{align*}
is radial, so that Lemma~\ref{Lem-Endpoint-Linear} is applicable.
As an application, using Minkowski's inequality in \eqref{Duhamel} and changing variables $\tau=t-s$ for
$t>s$, we deduce
\begin{align*}
  \|\Duh(uv)\|_{Y_4}
  &\leqslant\int_0^\infty\big\|K_1(\cdot)\big(u(s,\cdot)v(s,\cdot)\big)\big\|_{Y_4}\dd s\\
  &\lesssim\int_0^\infty\int_{\mb R^4}w(|x|)|u(s,x)v(s,x)|\dd x\dd s\\
  &\leqslant\|u\|_{X_4}\|v\|_{X_4}.
\end{align*}

Because $g\in\ml C_0^\infty(\mb R^4)$ and $w(|\cdot|)\in L^1_{\mathrm{loc}}(\mb R^4)$, the initial
data satisfy
\begin{align*}
  g\in L^2(\mb R^4)\cap L^1(\mb R^4,w(|x|)\dd x).
\end{align*}
With this help, Lemma~\ref{Lem-Endpoint-Linear} also yields
$\|\varepsilon K_1(\cdot)g\|_{Y_4}\leqslant C_g\varepsilon$.
Combining the last two estimates (with $u=v$) and recalling that $K_1(t)$ preserves radial symmetry and
real-valuedness, we obtain the following well-defined mapping:
\begin{align*}
  \ml T\colon
  u\in Y_4\mapsto\varepsilon K_1(\cdot)g+\Duh(u^2)\in Y_4.
\end{align*}
Recalling $|u|^2=u^2$ and $u^2-v^2=(u+v)(u-v)$, it is easy to justify
\begin{align*}
  \|\ml T u\|_{Y_4}&\leqslant C_g\varepsilon+C\|u\|_{Y_4}^2,\\
  \|\ml T u-\ml T v\|_{Y_4}&\leqslant C\big(\|u\|_{Y_4}+\|v\|_{Y_4}\big)\|u-v\|_{Y_4}.
\end{align*}
Choosing $\varepsilon>0$ so small that $4CC_g\varepsilon\leqslant\frac{1}{2}$, we conclude that
\begin{align*}
  \|\ml T u\|_{Y_4}\leqslant2C_g\varepsilon
  \ \ \mbox{and}\ \ \|\ml T u-\ml T v\|_{Y_4}\leqslant\frac{1}{2}\|u-v\|_{Y_4}
\end{align*}
for any $u,v$ in the closed ball of $Y_4$ centered at zero with radius $2C_g\varepsilon$.
Hence, $\ml T$ admits a unique fixed point $u$ in this ball.
Since $u^2\in L^1((0,\infty),L^2(\mb R^4))$, employing \eqref{Local-Linear} as in
Subsection~\ref{Sec-Global-Proof}, we conclude that $u$ admits a representative satisfying
\eqref{Solution-Class} as well as \eqref{Mild-Equation}.

The specific choice of $g$ in \eqref{Choice-g} illustrates that even for $g\in\ml C_0^\infty(\mb R^4)$
with $\widehat g(0)=\int_{\mb R^4}g(x)\dd x>0$, we have $K_1(\cdot)g\notin L^2_{t,x}$ (see
Appendix~\ref{App-Endpoint}), which motivates the introduction of the weighted space $X_4$.
Nevertheless, the above argument for $p=p_{\mathrm{crit}}(4)=2$ applies to any radial function
$g\in L^2(\mb R^4)\cap L^1(\mb R^4,w(|x|)\dd x)$.
Combining this observation with Theorem~\ref{Thm-Blowup}, we are able to get the following conclusion.

\begin{theorem}[Finite-time blow-up and global in-time existence in 4D]\label{Thm-Critical-Example}
  Let $n=4$ and consider the Cauchy problem \eqref{Main-Problem} with initial data
  $(u_0,u_1)=(0,\varepsilon g)$, where $\varepsilon>0$ and $g\in\ml C_0^\infty(\mb R^4)$ is radial and
  satisfies $\int_{\mb R^4}g(x)\dd x>0$.
  Then, the following statements hold.
  \begin{enumerate}[label=\textup{(\roman*)}]
    \item
      If $1<p<p_{\mathrm{crit}}(4)$, then the solution blows up in finite time for every $\varepsilon>0$.
    \item
      If $p=p_{\mathrm{crit}}(4)$, then there exists a radial global in-time mild solution for
      all $0<\varepsilon\ll 1$.
  \end{enumerate}
\end{theorem}

\appendix
\section{Proof of Lemma~\ref{Lem-Exterior}}\label{App-Exterior}

To estimate both $|u|$ and $|u|^p$ on $r>\ell+t$ with $\ell=R^{\frac{1}{p}}$, we shall first derive a
representation of $r^Nu$ on a half-line $(r_*,\infty)$.
Here, we need $r_*$ to be large compared with $\sqrt R$ in order to absorb the terms involving $r^Nu$ in
\eqref{Exterior-Comparison}.
On the other hand, we also need $\ell-r_*$ to be large compared with $\sqrt R$ to obtain the decay in
\eqref{Exterior-Bound}.
Thanks to \eqref{Two-Scales}, both requirements are fulfilled for any
$r_*\in[\frac{\ell}{4},\frac{\ell}{2}]$, which allows us to choose $r_*$ by averaging.

\subsection{The radial equation on an exterior half-line}\label{App-Radial}

Throughout this appendix, we take $v(t,r):=r^Nu(t,r)$.
Recalling $2N=n-1$ and the radial Laplacian formula in \cite[Section~2.2.1, p.~21]{Evans}, we may write
\begin{align*}
  r^N\Delta u=r^N\Big(u_{rr}+\frac{2N}{r}u_r\Big)
  =v_{rr}-\frac{N(N-1)}{r^2}v .
\end{align*}
Furthermore, denoting $F(t,r):=r^N|u(t,r)|^p$ and $Q(t,r):=N(N-1)r^{-2}v(t,r)$, we derive from
\eqref{Main-Problem} in the sense of distributions that
\begin{align}\label{Halfline-Equation}
  v_{tt}-v_{rr}-v_{rrt}=F(t,r)-(1+\partial_t)Q(t,r)
\end{align}
when $r>1$ (for convenience).

For $r>1$, applying the product rule, one has
\begin{align*}
  \|v(t,\cdot)\|_{H^2(1,\infty)}\lesssim_n\|u(t,\cdot)\|_{H^2(\mb R^n)}
\end{align*}
(see also \cite[p.~1528, after (2.4c)]{Sun-Yan}).
Combining \eqref{Solution-Class} with the Sobolev embedding $H^2\hookrightarrow L^{2p}$ used in
Subsection~\ref{Sec-Mass}, we deduce
\begin{align*}
  v\in\ml C([0,\infty),H^2(1,\infty))
  \ \ \mbox{and}\ \ v_t,F,Q\in\ml C([0,\infty),L^2(1,\infty)).
\end{align*}
In particular, $H^2(1,\infty)\hookrightarrow\ml C_b([1,\infty))$ provides a continuous trace $v(\cdot,r)$
at each $r>1$.

Let us choose $R$ so large that $\ell=R^{\frac{1}{p}}>4$ and $\supp u_0\cup\supp u_1\subset B_{\ell/4}$.
From $p<p_{\mathrm{Str}}(n)\leqslant 2$ for $n\geqslant 4$, one knows $y^{Np}\leqslant y^{n-1}$ for
$y\geqslant\frac{\ell}{4}>1$.
As a consequence,
\begin{align*}
  \int_{\ell/4}^{\ell/2}\int_0^{2R}|v(t,y)|^p\dd t\dd y
  \leqslant\frac{1}{|\mb S^{n-1}|}\int_0^{2R}\int_{B_{\ell/2}}|u(t,x)|^p\dd x\dd t
  \lesssim_n I_{2R}.
\end{align*}
By the mean value theorem for integrals, there exists $r_*=r_*(R)\in[\frac{\ell}{4},\frac{\ell}{2}]$
such that
\begin{align}
  \|v(\cdot,r_*)\|_{L^p(0,2R)}=\left(\frac{4}{\ell}\int_{\ell/4}^{\ell/2}
  \int_0^{2R}|v(t,y)|^p\dd t\dd y\right)^{1/p}\lesssim_n\ell^{-\frac{1}{p}}I_{2R}^{\frac{1}{p}} .
  \label{Boundary-Trace}
\end{align}
According to the support of the data, $v(0,\cdot)=v_t(0,\cdot)=0$ on
$(r_*,\infty)\subseteq(\frac{\ell}{4},\infty)$.
For $t>0$, we shall use \eqref{Boundary-Trace} to estimate the contribution from $v(t,r_*)$ subsequently.

\subsection{The half-line representation}\label{App-Kernels}

To describe the contribution from the boundary $r=r_*$, we need the factor $\mathrm e^{-a\psi(z)}$ in
\eqref{Average-Density}, where $\psi(z)=\frac{z}{\sqrt{1+z}}$.
As in the proof of \cite[Lemma~4.1]{Chen}, $\psi$ is a Bernstein function since
\begin{align*}
  \psi'(z)=\frac{1}{2}(1+z)^{-\frac{1}{2}}+\frac{1}{2}(1+z)^{-\frac{3}{2}}
\end{align*}
is completely monotone.
Employing \cite[Theorem~5.2]{Bernstein} and recalling $\psi(0)=0$, we obtain a weakly continuous family
of probability measures $\nu_a$ on $[0,\infty)$ satisfying
\begin{align}\label{Boundary-Kernel}
  \widetilde\nu_a(z)=\mathrm e^{-a\psi(z)}
  \ \ \mbox{for}\ \ a\geqslant0,\ z>0 .
\end{align}
Especially, $\nu_0=\delta_0$, the Dirac measure at $t=0$, and for $a>0$ we have
$\widetilde\nu_a(z)=(1+z)\widetilde\mu_a(z)$.
For the causal convolution in time, we write
\begin{align*}
  (\nu_a*_t f)(t):=\int_{[0,t]}f(t-s)\dd\nu_a(s).
\end{align*}
Via $\mathrm e^{-zt}=\mathrm e^{-z(t-s)}\mathrm e^{-zs}$, we may express
\begin{align*}
  \mathrm e^{-zt}(\nu_a*_t f)(t)
  =\int_{[0,t]}\mathrm e^{-z(t-s)}f(t-s)\,
  \mathrm e^{-zs}\dd\nu_a(s).
\end{align*}
Thus, for $z>0$, $1\leqslant q<\infty$ and $0<T\leqslant\infty$, employing Young's inequality together
with \eqref{Boundary-Kernel}, one claims
\begin{align}
  \|\mathrm e^{-zt}(\nu_a*_t f)(t)\|_{L^q(0,T)}
  &\leqslant\left(\int_{[0,\infty)}\mathrm e^{-zs}\dd\nu_a(s)\right)
  \|\mathrm e^{-zt}f(t)\|_{L^q(0,T)}\notag\\
  &=\mathrm e^{-a\psi(z)}\|\mathrm e^{-zt}f(t)\|_{L^q(0,T)} .
  \label{Weighted-Line-Kernels}
\end{align}

Concerning the two source terms in \eqref{Halfline-Equation}, let $G_1^{(1)}(t,x)$ denote the
one-dimensional velocity kernel.
We set
\begin{align*}
  G_0(t):=G_1^{(1)}(t,0)
  \ \ \mbox{and}\ \ V_0:=(1+\partial_t)G_0.
\end{align*}
By \cite[(4.10)]{Chen}, we know $\widetilde G_0(z)=\frac{1}{2z\sqrt{1+z}}$.
Recalling the following Laplace transform (denoted by $\mathcal L$) identities:
\begin{align*}
  \ml L\left[\frac{\mathrm e^{-t}}{\sqrt{\pi t}}\right](z)
  =\frac{1}{\sqrt{1+z}}
  \ \ \mbox{and}\ \ \ml L\left[\int_0^t f(s)\dd s\right](z)
  =\frac{\widetilde f(z)}{z},
\end{align*}
we immediately obtain
\begin{align}\label{Line-Kernels}
  G_0(t)=\frac{1}{2}\int_0^t\frac{\mathrm e^{-s}}{\sqrt{\pi s}}\dd s
  \ \ \mbox{and}\ \ V_0(t)=G_0(t)+\frac{\mathrm e^{-t}}{2\sqrt{\pi t}}
  \ \ \mbox{for}\ \ t>0 .
\end{align}
Since $G_0(0)=0$, differentiation of its causal extension produces no boundary term, so
\begin{align*}
  \widetilde V_0(z)=(1+z)\widetilde G_0(z)=\frac{1}{2\psi(z)} .
\end{align*}

We claim that for each $r>r_*$, it holds in $L^p(0,2R)$ that
\begin{align}
  v(\cdot,r)&=\nu_{r-r_*}*_t v(\cdot,r_*)\notag\\
  &\quad+\int_{r_*}^\infty
  \big(\nu_{|r-y|}-\nu_{r+y-2r_*}\big)*_t
  \big(G_0*_t F(\cdot,y)-V_0*_t Q(\cdot,y)\big)\dd y .
  \label{Halfline-Representation}
\end{align}
In order to justify the Laplace transform without any growth assumption on $v$ as $t\to\infty$ (e.g.
$\|v(t,\cdot)\|_{H^2(r_*,\infty)}\leqslant C\mathrm e^{ct}$ for some $C,c>0$), we take a smooth cutoff
$\eta$ equal to one on $[0,2R]$ and zero on $[2R+1,\infty)$.
Applying the product rule to \eqref{Halfline-Equation}, we obtain
\begin{align*}
  (\eta v)_{tt}-(\eta v)_{rr}-(\eta v)_{rrt}
  &=\eta F(t,r)-(1+\partial_t)\bigl(\eta Q(t,r)\bigr)+\underbrace{2\eta'v_t+\eta''v-\eta'v_{rr}+\eta'Q}_{=:J(t,r)} .
\end{align*}
Recalling $v(0,\cdot)=v_t(0,\cdot)=Q(0,\cdot)=0$ on $(r_*,\infty)$ and taking the Laplace transform with
respect to $t$, we derive
\begin{align*}
  \big(z^2-(1+z)\partial_r^2\big)\widetilde{\eta v}
  =\widetilde{\eta F}-(1+z)\widetilde{\eta Q}+\widetilde J.
\end{align*}
Since $\widetilde{\eta v}\in H^2(r_*,\infty)$, its trace at $r_*$ is the Laplace transform
of $\eta v(\cdot,r_*)$.
Recalling $\psi(z)=\frac{z}{\sqrt{1+z}}$, we may write
\begin{align*}
  z^2-(1+z)\partial_r^2=(1+z)\bigl([\psi(z)]^2-\partial_r^2\bigr).
\end{align*}
We next consider separately the contributions from the boundary value and the source terms.
\begin{itemize}
  \item \textbf{The homogeneous equation with nonzero boundary data.}
    Since $\psi(z)>0$ for $z>0$, the corresponding homogeneous equation admits a unique solution
    $\mathrm e^{-(r-r_*)\psi(z)}$ in $L^2(r_*,\infty)$ with boundary value one at $r=r_*$ obviously.
    Hence, recalling \eqref{Boundary-Kernel}, the contribution from the boundary value is given by
    \begin{align*}
      \mathrm e^{-(r-r_*)\psi(z)}\widetilde{\eta v}(z,r_*)
      =\widetilde\nu_{r-r_*}(z)\widetilde{\eta v}(z,r_*).
    \end{align*}

  \item \textbf{The inhomogeneous equation with zero boundary data.}
    To obtain zero boundary value at $r=r_*$, we subtract the kernel at the reflected point $2r_*-y$ as
    in \cite[(4.12)--(4.13)]{Chen}, since $|r-y|=r+y-2r_*$ at $r=r_*$ for $y>r_*$.
    Namely, the Dirichlet kernel is given by
    \begin{align*}
      \frac{\mathrm e^{-|r-y|\psi(z)}-\mathrm e^{-(r+y-2r_*)\psi(z)}}{2(1+z)\psi(z)}
      =\big(\widetilde\nu_{|r-y|}(z)-\widetilde\nu_{r+y-2r_*}(z)\big)\widetilde G_0(z).
    \end{align*}
    Concerning the source term $-(1+z)\widetilde{\eta Q}$, we may further take into account the identity
    $(1+z)\widetilde G_0(z)=\widetilde V_0(z)$.
\end{itemize}
Combining the above two contributions, we arrive at
\begin{align*}
  \widetilde{\eta v}(z,r)
  &=\widetilde\nu_{r-r_*}(z)\widetilde{\eta v}(z,r_*)\\
  &\quad+\int_{r_*}^\infty
  \big(\widetilde\nu_{|r-y|}(z)-\widetilde\nu_{r+y-2r_*}(z)\big)\Big[
  \widetilde G_0(z)\big(\widetilde{\eta F}(z,y)+\widetilde J(z,y)\big)
  -\widetilde V_0(z)\widetilde{\eta Q}(z,y)\Big]\dd y .
\end{align*}
It remains to justify the spatial integration in \eqref{Halfline-Representation} and its interchange with
the Laplace transform.
For $(K,H)\in\{ (G_0,\eta F+J), (V_0,\eta Q)\}$, the regularity of $v,v_t,F,Q$ obtained in
Subsection~\ref{App-Radial} and the compact support of $\eta$ imply
$H\in L^2((0,\infty)\times(r_*,\infty))$ with $H=0$ for $t>2R+1$.
Employing \eqref{Weighted-Line-Kernels} and Young's inequality, for $q\in\{1,p\}$ we estimate
\begin{align*}
  \bigl\|\mathrm e^{-zt}\bigl(\nu_a*_t K*_t H(\cdot,y)\bigr)(t)\bigr\|_{L^q(0,\infty)}
  &\leqslant\mathrm e^{-a\psi(z)}
  \bigl\|\mathrm e^{-zt}\bigl(K*_t H(\cdot,y)\bigr)(t)\bigr\|_{L^q(0,\infty)}\\
  &\leqslant\mathrm e^{-a\psi(z)}
  \underbrace{\|\mathrm e^{-zt}K(t)\|_{L^1(0,\infty)}}_{=\widetilde K(z)}
  \|\mathrm e^{-zt}H(t,y)\|_{L^q(0,\infty)}\\
  &\leqslant\mathrm e^{-a\psi(z)}\widetilde K(z)
  \|H(\cdot,y)\|_{L^q(0,2R+1)},
\end{align*}
where we used $K\geqslant0$ and $H(t,y)=0$ for $t>2R+1$.
Because of $r+y-2r_*\geqslant|r-y|$ and $q\leqslant2$, for both distances $a=|r-y|$ and $a=r+y-2r_*$, we
employ H\"older's inequality in $t$ and the Cauchy--Schwarz inequality in $y$ to obtain
\begin{align*}
  &\int_{r_*}^\infty\mathrm e^{-a\psi(z)}
  \|H(\cdot,y)\|_{L^q(0,2R+1)}\dd y
  \leqslant(2R+1)^{\frac{1}{q}-\frac{1}{2}}
  \int_{r_*}^\infty\mathrm e^{-|r-y|\psi(z)}
  \|H(\cdot,y)\|_{L^2(0,2R+1)}\dd y\\
  &\qquad\leqslant(2R+1)^{\frac{1}{q}-\frac{1}{2}}
  \underbrace{\left(\int_{\mb R}\mathrm e^{-2|r-y|\psi(z)}\dd y\right)^{1/2}}_{=\frac{1}{\sqrt{\psi(z)}}}
  \|H\|_{L^2((0,\infty)\times(r_*,\infty))}\\
  &\qquad=\frac{(2R+1)^{\frac{1}{q}-\frac{1}{2}}}{\sqrt{\psi(z)}}
  \|H\|_{L^2((0,\infty)\times(r_*,\infty))}.
\end{align*}
Combining the last two estimates, we arrive at
\begin{align*}
  \int_{r_*}^\infty
  \bigl\|\mathrm e^{-zt}\bigl(\nu_a*_t K*_t H(\cdot,y)\bigl)(t)\bigl\|_{L^q(0,\infty)}\dd y
  \lesssim_R \frac{\widetilde K(z)}{\sqrt{\psi(z)}}
  \|H\|_{L^2((0,\infty)\times(r_*,\infty))}<\infty
\end{align*}
for $q\in\{1,p\}$.
In particular, the case $q=1$ allows us to interchange the spatial integration and the Laplace transform
by Fubini's theorem, while the case $q=p$ guarantees that the spatial integral in
\eqref{Halfline-Representation} is well defined in $L^p(0,2R)$.
By uniqueness of the Laplace transform, one arrives at \eqref{Halfline-Representation} with $v,F,Q$
replaced by $\eta v,\eta F+J,\eta Q$, respectively.
Since $J$ is supported in $[2R,2R+1]$ in time, causality of the convolutions
yields~\eqref{Halfline-Representation} on $(0,2R)$.

\subsection{The weighted exterior estimate}\label{App-Absorption}

With the aim of obtaining the decay in \eqref{Exterior-Bound}, we need $b\ell\to\infty$ as $R\to\infty$,
keeping $(\alpha_b-b)t$ bounded for $0<t<2R$.
In Subsection~\ref{Sec-Earlier} we took $b=\frac{1}{\ell}$.
Here, we choose $b=R^{-\frac{1}{2}}$ since \eqref{Two-Scales} and \eqref{Adjoint-Rate} imply
\begin{align*}
  b\ell=\frac{\ell}{\sqrt R}\to\infty,\ \ \psi(\alpha_b)=b\ \ \mbox{and}\ \ 0\leqslant\alpha_b-b\lesssim b^2=\frac{1}{R}.
\end{align*}
For any fixed $\rho\geqslant r_*$, let us introduce
\begin{align*}
  E_\rho(r):=\mathrm e^{-b|\rho-r|}
  \ \ \mbox{and}\ \ M_\rho:=\sup_{r\geqslant r_*}E_\rho(r)
  \|\mathrm e^{-\alpha_b t}v(t,r)\|_{L^p(0,2R)} .
\end{align*}
Since $E_\rho\leqslant1$ and $v\in\ml C([0,2R],H^2(1,\infty))$ by Subsection~\ref{App-Radial}, we
have $M_\rho<\infty$.
For both $a=|r-y|$ and $a=r+y-2r_*$ in \eqref{Halfline-Representation}, we can transfer the weight from
$r$ to $y$ by combining the factor $\mathrm e^{-a\psi(\alpha_b)}$ in \eqref{Weighted-Line-Kernels} with
the triangle inequality, namely,
\begin{align}\label{Weight-Transfer}
  E_\rho(r)\mathrm e^{-ba}\leqslant E_\rho(y)
  \ \ \mbox{for}\ \ a\geqslant|r-y| .
\end{align}

By \eqref{Line-Kernels}, $0\leqslant G_0\leqslant\frac{1}{2}$ and $V_0\geqslant0$.
Hence,
\begin{align*}
  \|\mathrm e^{-\alpha_b t}G_0(t)\|_{L^p(0,\infty)}\lesssim b^{-\frac{1}{p}}
  \ \ \mbox{and}\ \ \|\mathrm e^{-\alpha_b t}V_0(t)\|_{L^1(0,\infty)}
  =\widetilde V_0(\alpha_b)=\frac{1}{2b}.
\end{align*}
Employing \eqref{Weighted-Line-Kernels} with $z=\alpha_b$, \eqref{Weight-Transfer} and Young's inequality
in time, for either distance we obtain
\begin{align*}
  E_\rho(r)\bigl\|\mathrm e^{-\alpha_b t}\bigl(\nu_a*_t G_0*_t F(\cdot,y)\bigr)(t)\bigr\|_{L^p(0,2R)}
  &\lesssim b^{-\frac{1}{p}}E_\rho(y)\int_0^{2R}\mathrm e^{-\alpha_b s}F(s,y)\dd s,\\
  E_\rho(r)\bigl\|\mathrm e^{-\alpha_b t}\bigl(\nu_a*_t V_0*_t Q(\cdot,y)\bigr)(t)\bigr\|_{L^p(0,2R)}
  &\leqslant\frac{N(N-1)}{2b}y^{-2}M_\rho .
\end{align*}
For the boundary term we use \eqref{Weight-Transfer} with $y=r_*$ and $a=r-r_*$.
Thus, applying Minkowski's inequality in $y$ to \eqref{Halfline-Representation} and taking the supremum
over $r\geqslant r_*$, we find
\begin{align}
  M_\rho&\leqslant E_\rho(r_*)\|v(\cdot,r_*)\|_{L^p(0,2R)}
  +Cb^{-\frac{1}{p}}\int_{r_*}^\infty E_\rho(y)
  \int_0^{2R}\mathrm e^{-\alpha_b s}F(s,y)\dd s\dd y\notag\\
  &\quad+\frac{N(N-1)}{b}\int_{r_*}^\infty y^{-2}M_\rho\dd y .
  \label{Exterior-Comparison}
\end{align}

We split the double integral in \eqref{Exterior-Comparison} according to $y\leqslant s$ and $s<y$.
\begin{itemize}
  \item
    In the first scenario, recalling $\alpha_b\geqslant b$ and $|\rho-y|+s\geqslant\rho$ for
    $y\leqslant s$, we know
    \begin{align*}
      E_\rho(y)\mathrm e^{-\alpha_b s}
      \leqslant\mathrm e^{-b(|\rho-y|+s)}
      \leqslant\mathrm e^{-b\rho} .
    \end{align*}
    Thus, employing $y^N\leqslant y^{n-1}$ for $y\geqslant r_*>1$, we estimate
    \begin{align*}
      \int_{r_*}^{2R}E_\rho(y)\int_y^{2R}
      \mathrm e^{-\alpha_b s}F(s,y)\dd s\dd y
      &\leqslant\mathrm e^{-b\rho}
      \int_{r_*}^{2R}\int_y^{2R}
      y^N|u(s,y)|^p\dd s\dd y\\
      &\lesssim\mathrm e^{-b\rho}I_{2R} .
    \end{align*}
  \item
    In the second scenario, we write $F=|v|\,|u|^{p-1}$ to make use of $M_\rho$.
    For any $\bar r\geqslant r_*$, applying H\"older's inequality on $\bar r<y<2\bar r$ and
    $0<s<\min\{2R,y\}$, we derive
    \begin{align*}
      &\int_{\bar r}^{2\bar r}E_\rho(y)\int_0^{\min\{2R,y\}}\mathrm e^{-\alpha_b s}F(s,y)\dd s\dd y\\
      &\leqslant\left(\int_{\bar r}^{2\bar r}[E_\rho(y)]^p
      \int_0^{2R}\mathrm e^{-p\alpha_b s}|v(s,y)|^p\dd s\dd y\right)^{1/p}
      \left(\int_{\bar r}^{2\bar r}\int_0^{\min\{2R,y\}}|u(s,y)|^p\dd s\dd y\right)^{1/p'}\\
      &\lesssim M_\rho\,\bar r^{\frac{1}{p}}\big(\bar r^{1-n}I_{2\bar r}\big)^{\frac{1}{p'}}
      \lesssim M_\rho\,\bar r^{\frac{1}{p}+\frac{2-2p'}{p'}}
      =M_\rho\,\bar r^{-\frac{1}{p}} .
    \end{align*}
    Here, $s<y<2\bar r$ allows us to use $I_{2\bar r}$ after passing to polar coordinates.
    In the last inequality, we employed \eqref{Cylinder-Upper} at radius $2\bar r$.
    Indeed, via the global in-time existence assumption and $r_*\geqslant\frac{\ell}{4}$, this upper
    bound holds for all $\bar r\geqslant r_*$ once $R$ is sufficiently large.

    Summing over $j\geqslant0$ with $\bar r=2^jr_*$, one notices
    \begin{align*}
      &\int_{r_*}^\infty E_\rho(y)
      \int_0^{\min\{y,2R\}}\mathrm e^{-\alpha_b s}F(s,y)\dd s\dd y\lesssim M_\rho\sum_{j=0}^\infty(2^jr_*)^{-\frac{1}{p}}
      \lesssim M_\rho r_*^{-\frac{1}{p}} .
    \end{align*}
\end{itemize}
Using $\int_{r_*}^\infty y^{-2}\dd y=r_*^{-1}$ in \eqref{Exterior-Comparison}, we deduce from
\eqref{Boundary-Trace} that
\begin{align*}
  M_\rho&\leqslant C\mathrm e^{-b(\rho-r_*)}
  \left(\ell^{-\frac{1}{p}}I_{2R}^{\frac{1}{p}}+b^{-\frac{1}{p}}I_{2R}\right)
  +C\left((br_*)^{-\frac{1}{p}}+(br_*)^{-1}\right)M_\rho .
\end{align*}
Thanks to $br_*\geqslant\frac{\ell}{4\sqrt R}\to\infty$ as $R\to\infty$, we are able to absorb the last
term uniformly in $\rho$.
Now taking $\rho=r$, we have $E_r(r)=1$.
Multiplying the resulting estimate by $\mathrm e^{b(r-r_*)}$ and using \eqref{Cylinder-Upper} again for
$I_{2R}$, we conclude
\begin{align}\label{Exterior-Strong-Weight}
  \|\mathrm e^{b(r-r_*)-\alpha_b t}v(t,r)\|_{L^p(0,2R)}
  \lesssim R^{n+1}
  \ \ \mbox{for}\ \ r\geqslant r_* .
\end{align}

Eventually, let $\lambda\in\{1,p\}$.
For $0<t<2R$ and $r>\ell+t$, we have $r-t-r_*\geqslant\frac{1}{2}(r-t)$ and $(\alpha_b-b)t\lesssim1$.
Taking $R$ so large that $\frac{1}{\ell}\leqslant\frac{b}{4}$, we obtain
\begin{align*}
  \lambda\big(b(r-r_*)-\alpha_b t\big)-\frac{r-t}{\ell}
  &=\lambda b(r-t-r_*)-\lambda(\alpha_b-b)t-\frac{r-t}{\ell}\\
  &\geqslant\left(\frac{1}{2\sqrt R}-\frac{1}{\ell}\right)(r-t)-C\\
  &\geqslant\frac{r-t}{4\sqrt R}-C
  \geqslant\frac{\ell}{8\sqrt R}+\frac{r}{8R}-C,
\end{align*}
where the last step follows from $r-t>\ell$ and $\frac{r-t}{\sqrt R}\geqslant\frac{r}{R}-2$.
Recalling $v=r^Nu$ and applying H\"older's inequality in $t$ together with
\eqref{Exterior-Strong-Weight}, we deduce
\begin{align*}
  &\int_0^{2R}\int_{|x|>\ell+t}\mathrm e^{\frac{|x|-t}{\ell}}|u(t,x)|^\lambda\dd x\dd t\\
  &\qquad\lesssim\mathrm e^{-\frac{\ell}{8\sqrt R}}R^{1-\frac{\lambda}{p}}
  \int_\ell^\infty r^{n-1-N\lambda}\mathrm e^{-\frac{r}{8R}}
  \|\mathrm e^{b(r-r_*)-\alpha_b t}v(t,r)\|_{L^p(0,2R)}^\lambda\dd r\\
  &\qquad\lesssim\mathrm e^{-\frac{\ell}{8\sqrt R}}R^{1-\frac{\lambda}{p}+\lambda(n+1)+n-N\lambda}\\
  &\qquad\lesssim_\vartheta R^{-\vartheta}
\end{align*}
for every $\vartheta>0$, in which we used $n-1-N\lambda=N(2-\lambda)\geqslant0$, whereas
$\frac{\ell}{\sqrt R}=R^{\frac{1}{p}-\frac{1}{2}}$ with $p<2$.
Adding the estimates for $\lambda=1$ and $\lambda=p$ proves \eqref{Exterior-Bound}.

\section{A weighted space-time estimate in 4D}\label{App-Endpoint}

\begin{lemma}\label{Lem-Endpoint-Linear}
  Let $n=4$ and $w(r):=r^{-2}+r^{-\frac{1}{2}}$ for $r>0$.
  For every radial $h\in L^2(\mb R^4)\cap L^1(\mb R^4,w(|x|)\dd x)$, the velocity propagator satisfies
  \begin{align}\label{Endpoint-Linear}
    \|K_1(\cdot)h\|_{X_4}+\|\nabla K_1(\cdot)h\|_{L^2_{t,x}}
    \lesssim\int_{\mb R^4}w(|x|)|h(x)|\dd x ,
  \end{align}
  where $X_4$ is defined by \eqref{Endpoint-Norm}.
\end{lemma}

\begin{proof}
  We first use the radial symmetry of $h$ to estimate its negative Sobolev norms.
  Let $s\in\{1,\frac{3}{2}\}$ and $\varphi\in\ml S(\mb R^4)$.
  Applying the trace estimate in \cite[(3.3)]{Hidano-Metcalfe-Smith-Sogge-Zhou} (see also
  \cite[Corollary~1.2]{Fang-Wang}) to $\varphi$, we can obtain
  \begin{align*}
    |\langle h,\varphi\rangle|
    &\lesssim\int_0^\infty |h(r)|\,\|\varphi(r\,\cdot)\|_{L^2(\mb S^3)}r^3\dd r\\
    &\lesssim\int_0^\infty |h(r)|\,r^{s-2}\||D|^s\varphi\|_{L^2}\,r^3\dd r\\
    &\lesssim\||D|^s\varphi\|_{L^2}\int_{\mb R^4}|x|^{s-2}|h(x)|\dd x .
  \end{align*}
  Taking $\varphi=|D|^{-s}f$ with $\widehat f\in\ml C_0^\infty(\mb R^4\setminus\{0\})$ yields
  \begin{align*}
    \left|\int_{\mb R^4}|\xi|^{-s}\widehat h(\xi)\overline{\widehat f(\xi)}\dd\xi\right|
    \lesssim\|\widehat f\|_{L^2}\int_{\mb R^4}|x|^{s-2}|h(x)|\dd x .
  \end{align*}
  Taking into account the density of these $\widehat f$ in $L^2$ and $L^2$ duality, we deduce
  $|\xi|^{-s}\widehat h\in L^2$.
  Since $r^{-1}+r^{-\frac{1}{2}}\lesssim w(r)$, the last estimate gives
  \begin{align}\label{Endpoint-Trace}
    \||D|^{-1}h\|_{L^2}+\||D|^{-\frac{3}{2}}h\|_{L^2}
    \lesssim\int_{\mb R^4}w(|x|)|h(x)|\dd x .
  \end{align}

  For $\rho=|\xi|>0$, both $k(t):=k_1(t,\xi)$ and $k'(t)$ decay exponentially as $t\to\infty$ since the
  characteristic roots have negative real parts.
  Recalling $k(0)=0$ and $k'(0)=1$, we integrate the energy identity in Subsection~\ref{Sec-Linear}
  to get
  \begin{align*}
    2\rho^2\int_0^\infty |k'(t)|^2\dd t=1 .
  \end{align*}
  On the other hand, multiplying the equation $k''+\rho^2k'+\rho^2k=0$ by $k$ and integrating by parts,
  we have
  \begin{align*}
    \rho^2\int_0^\infty |k(t)|^2\dd t
    =\int_0^\infty |k'(t)|^2\dd t=\frac{1}{2\rho^2}.
  \end{align*}
  Thus, Plancherel's theorem and Tonelli's theorem yield
  \begin{align}\label{Endpoint-Plancherel}
    \|K_1(\cdot)f\|_{L^2_{t,x}}^2
    =\frac{1}{2(2\pi)^4}\int_{\mb R^4}|\xi|^{-4}|\widehat f(\xi)|^2\dd\xi
    \ \ \mbox{for}\ \ f\in L^2.
  \end{align}
  Carrying the additional factor $|\xi|^2$ for the gradient in the last integral and employing Hardy's
  inequality in $\mathbb R^4$, one obtains
  \begin{align*}
    \big\||x|^{-1}K_1(\cdot)h\big\|_{L^2_{t,x}}
    \leqslant\|\nabla K_1(\cdot)h\|_{L^2_{t,x}}
    =\frac{1}{\sqrt{2}}\||D|^{-1}h\|_{L^2},
  \end{align*}
  which is bounded by \eqref{Endpoint-Trace}.

  It remains to estimate the integral with the weight $|x|^{-\frac{1}{2}}$ in \eqref{Endpoint-Norm}.
  Remark that for $g$ in \mbox{Theorem~\ref{Thm-Critical-Example}}, $\widehat g(0)>0$ and the continuity
  of $\widehat g$ imply
  \begin{align*}
    &|\widehat g(\xi)|\geqslant\frac{1}{2}\widehat g(0)=\frac{1}{2}\int_{\mb R^4}g(x)\dd x>0
    \ \ \mbox{for}\ \ |\xi|\leqslant\delta_0,
    \end{align*}
    so that
    \begin{align*}
    \int_{\delta<|\xi|<\delta_0}|\xi|^{-4}|\widehat g(\xi)|^2\dd\xi
    \gtrsim\int_\delta^{\delta_0}\frac{\dd\rho}{\rho}
    =\log\frac{\delta_0}{\delta}\to\infty
    \ \ \mbox{as}\ \ \delta\downarrow0
  \end{align*}
  for some fixed $\delta_0>0$.
  In view of \eqref{Endpoint-Plancherel}, one claims
  \begin{align*}
    \int_0^\infty\int_{\mb R^4}|K_1(t)g(x)|^2\dd x\dd t=\infty .
  \end{align*}
  For deriving the weighted space-time estimate in \eqref{Endpoint-Linear}, we shall first estimate the
  space-time integral on $B_R$ and then recover the weight $w(|x|)$ by integrating with respect to $R$.

  Recall from the proof of Lemma~\ref{Lem-Time-Weight} that $\int_0^\infty\mu_a(t)\dd t=1$ for $a>0$.
  Moreover, applying \cite[Proposition~4.3 at radius zero]{Chen} and recalling \eqref{Line-Kernels},
  we have
  \begin{align*}
    \int_0^\infty\mu_a(t)\dd a=2G_0(t)\leqslant1 .
  \end{align*}
  For $R>0$ and $f,|D|^{-1}f\in L^2$, the Cauchy--Schwarz inequality with respect to $\mu_a(t)\dd a$ in
  \eqref{Free-Wave-Average} and Tonelli's theorem give
  \begin{align}
    A_R(f):=\int_0^\infty\|K_1(t)f\|_{L^2(B_R)}^2\dd t
    &\leqslant\int_0^\infty\int_0^\infty\mu_a(t)\|W(a)f\|_{L^2(B_R)}^2\dd a\dd t\notag\\
    &=\int_0^\infty\|W(a)f\|_{L^2(B_R)}^2\dd a\notag\\
    &\lesssim R\||D|^{-1}f\|_{L^2}^2 .
    \label{Endpoint-Ball}
  \end{align}
  In the last step, we applied \cite[Lemma~2.2 with $\gamma=0$]{Hidano-Metcalfe-Smith-Sogge-Zhou} with a
  cutoff equal to one on $B_1$ to the two half-waves $\mathrm e^{\pm ia|D|}|D|^{-1}f$.
  Indeed, changing variables $(a,x)=(R\tau,Ry)$ gives a factor $R^5$ in the space-time integral, while
  $\|(|D|^{-1}f)(R\,\cdot)\|_{L^2}^2=R^{-4}\||D|^{-1}f\|_{L^2}^2$.

  Let us combine \eqref{Endpoint-Ball} and \eqref{Endpoint-Plancherel} to estimate $A_R(h)$.
  The corresponding weights $R|\xi|^{-2}$ and $|\xi|^{-4}$ coincide when $R|\xi|^2=1$.
  To compensate for the singularity of $|\xi|^{-4}$ at low frequencies in the second estimate, we
  decompose $h$ by taking
  \begin{align*}
    h_R:=(1+R|D|^2)^{-1}h\ \ \mbox{so that}\ \ h-h_R=R|D|^2h_R .
  \end{align*}
  Thanks to
  \begin{align*}
    \big\||D|^{-1}h_R\big\|_{L^2}
    \leqslant\big\||D|^{-1}h\big\|_{L^2}<\infty
  \end{align*}
  by \eqref{Endpoint-Trace} with $s=1$, we may apply \eqref{Endpoint-Ball} to $h_R$ and
  \eqref{Endpoint-Plancherel} to $h-h_R$.
  Namely, writing $\rho=|\xi|$, we derive
  \begin{align*}
    A_R(h)&\leqslant2A_R(h_R)+2\|K_1(\cdot)(h-h_R)\|_{L^2_{t,x}}^2\\
    &\lesssim R\||D|^{-1}h_R\|_{L^2}^2+R^2\|h_R\|_{L^2}^2\\
    &\lesssim\int_{\mb R^4}\left(\frac{R}{\rho^2(1+R\rho^2)^2}
    +\frac{R^2}{(1+R\rho^2)^2}\right)|\widehat h(\xi)|^2\dd\xi\\
    &=\int_{\mb R^4}\frac{R|\widehat h(\xi)|^2}{\rho^2(1+R\rho^2)}\dd\xi .
  \end{align*}

  Finally, writing $r^{-\frac{1}{2}}=\frac{1}{2}\int_r^\infty R^{-\frac{3}{2}}\dd R$ and employing
  Tonelli's theorem, we conclude
  \begin{align*}
    \big\||x|^{-\frac{1}{4}}K_1(\cdot)h\big\|_{L^2_{t,x}}^2
    &=\frac{1}{2}\int_0^\infty R^{-\frac{3}{2}}A_R(h)\dd R\\
    &\lesssim\int_{\mb R^4}\frac{|\widehat h(\xi)|^2}{\rho^2}
    \int_0^\infty\frac{\dd R}{\sqrt R(1+R\rho^2)}\dd\xi\\
    &=\int_{\mb R^4}|\xi|^{-3}|\widehat h(\xi)|^2\dd\xi
    \int_0^\infty\frac{\dd\sigma}{\sqrt{\sigma}(1+\sigma)}\\
    &\lesssim \||D|^{-\frac{3}{2}}h\|_{L^2}^2 ,
  \end{align*}
  where we used $\sigma=R|\xi|^2$ and the integrability of $\sigma^{-\frac{1}{2}}(1+\sigma)^{-1}$ at zero
  and infinity.
  Combining this estimate with the bounds for $|x|^{-1}K_1(\cdot)h$ and $\nabla K_1(\cdot)h$, we obtain
  \eqref{Endpoint-Linear} by \eqref{Endpoint-Trace}.
\end{proof}

\section*{Acknowledgments}

Wenhui Chen is supported in part by the National Natural Science Foundation of China (Grant~No.~12301270)
and by the Guangdong Basic and Applied Basic Research Foundation (Grant~No.~2025A1515010240).

\end{document}